\documentclass[reqno,11pt]{amsart}
\usepackage{amsmath,amsfonts,amssymb,amsthm}

\usepackage{latexsym,bm,graphicx}
\usepackage{mathrsfs}
\usepackage{color}

\newtheorem{thm}{Theorem}[section]
\newtheorem{prop}[thm]{Proposition}

\theoremstyle{definition}
\theoremstyle{remark}

\newtheorem{defn}[thm]{Definition}
\newtheorem{remark}[thm]{Remark}

\numberwithin{equation}{section}

\def\XXint#1#2#3{{\setbox0=\hbox{$#1{#2#3}{\int}$ }
		\vcenter{\hbox{$#2#3$ }}\kern-.6\wd0}}

\title{Fiber bundle theorems for collapsing Alexandrov spaces}

\author{Yin Jiang} \address{School of Mathematical sciences, Beihang University, Beijing, P.R.C.}\email{jiangyin@buaa.edu.cn} 
\author{XuChao Yao} \address{School of Science, University of Emergency Management, Sanhe, Langfang, Hebei, P.R.C.} \email{qiujuli@vip.sina.com}

\begin{document}
	
	\maketitle
	
	\bibliographystyle{amsplain}
	
	\begin{abstract}
		We remove the addition volume condition in Fujioka's paper \cite{Fujiokafibration}, and prove that: For n dimensional Alexandrov spaces $X_i$, collapsing to an m dimensional Alexandrov space $Y$ with mild singularity, then for i large, there is a fiber bundle map $f_i:X_i\to Y$ which is also an almost Lipschitz submersion. This answers the substantive question of Yamaguchi in \cite{Yamaguchibundleconjecture}. We also prove that for an n dimensional Alexandrov space X, if every r-ball is $\delta r$ Gromov-Hausdorff close to an r-ball in $R^m$ for some $r\le 1$, then there exists an m dimensional  Riemannian manifold $(M,g)$ and a fiber bundle map $f:X\to M$.
	\end{abstract}

	\section{Introduction}
	Yamaguchi's fiber bundle theorem \cite{YamaguchiAnnals} says: Let $M_i$ be complete, n dimensional Riemannian manifolds with sectional curvature $\ge -1$, diameter $diam M_i \le D$,  suppose that $M_i$ Gromov-Hausdorff converge to an $m(<n)$ dimensional Riemannian manifold M, i.e. collapsing. Then for i large, there is a fiber bundle map $f_i: M_i \to M$. Later in the paper \cite{Yamaguchibundleconjecture}, Yamaguchi shows that for n dimensional Alexandrov space $X_i$ with curvature $\ge -1$, collapsing to an $m(<n)$ dimensional Alexandrov space Y with mild singularity, i.e. every point of Y has an $(m,\delta)$ strainer with length $\ge l$. Then for i large, there is a $\kappa(\delta)$ almost Lipschitz submersion map $f:X_i\to Y$. Yamaguchi conjectured that this map is a fiber bundle. Rong and Xu \cite{RongXuadvance} showed that if every fiber of f is a topological manifold, then $f:X_i \to Y$ is a fiber bundle. Xu \cite{XuHurewiczfibration} (see also Xu-Yao \cite{XuYao}) proved that f is a Hurewicz fibration. In the paper \cite{Fujiokafibration}, Fujioka give another construction $f:X_i \to Y$, different from Yamaguchi's, and proved that: if in addition that the volume of space of direction of points in $X_i$ has uniform lower bound, then f is a locally trivial fiber bundle. One of our main result of this paper is that, we can remove the additional assumption by Fujioka. Hence, we can prove the following theorem, which answers the substantive question of Yamaguchi.
	\begin{thm}\label{thmmain}
	For any positive integer m, there exists small $\delta_m>0$: Let Y be a compact m-dimensional Alexandrov space with curvature $\ge -1$, without boundary. Suppose that every point has an $(m,\delta)$ strainer with length l, 
\begin{equation}
\delta<\delta_m, 0<l\le 1.	
\end{equation} 
Then there exists a function $\tau_1(\delta)$, $\tau_1(\delta)\to 0$ as $\delta \to 0$. For any integer $n>m$, let X be a complete  n-dimensional Alexandrov space with curvature $\ge -1$, without boundary. If the Gromov-Hausdorff distance of $X$ and $Y$ satisfies 
\begin{equation}\label{thmlidGH}
d_{GH}(X,Y)\le  \tau_1(\delta) \delta l.
\end{equation}
	then there exists a locally trivial fiber bundle $f: X\to Y$ which is also a $\kappa(\delta)$-almost Lipschitz submersion in the following sense:
		\begin{equation}\label{thmlisubmersion}
			|\frac{|f(x)f(y)|}{|xy|}-\sin \inf_z \angle yxz|<\kappa(\delta)
		\end{equation}
		for any $x,y\in M$, where the infimum is taken over all $z\in f^{-1}(f(x))$.  $\kappa(\delta)\to 0$ as $\delta \to 0$. 
	\end{thm}
\begin{remark}
For the chosen of $\tau_1(\delta)$, see remark \ref{remark4}. In this theorem, Y maybe non-compact. In fact, if we weaken the condition, we can get the following theorem: For any positive integer m, there exists a small number $\delta_m$. Let Y be a complete m dimensional Alexandrov space with curvature $\ge -1$, without boundary. Suppose that there exists $r_0$, $0<r_0\le 1$, for any point $y\in Y$,
\begin{equation}
d_{GH}(B(y,r_0),B(0,r))<\delta r_0,
\end{equation}
where $\delta<\delta_m$. Then there exists $\tau_1(\delta)$, $\tau_1(\delta) \to 0$ as $\delta \to 0$. If X is a complete $n (\ge m)$ dimensional Alexandrov space with curvature $\ge -1$, without boundary, and there exists a map $\theta:X \to Y$ such that for any $x\in X$,
\begin{equation}
\theta: B(x,r_0)\to B(\theta(x),r_0)
\end{equation}
is a $\tau_1(\delta) \delta r_0$ -approximation. Then there exists a locally trivial fiber bundle map $f:X\to Y$. In this case, the fiber may not be path connected. In fact, there exists a covering space $\pi:\bar{Y}\to Y$ and a locally trivial fiber bundle map $\bar{f}:X\to \bar{Y}$, $\pi\circ \bar{f}=f$, and the fiber of $\bar{f}$ is path connected. $\bar{f}$ is also a locally $\kappa(\delta)$-almost Lipschitz submersion. 
\end{remark}

\begin{remark}
	If $Y$ is a Riemannian manifold, then the construction is a small modification of Fujioka's construction \cite{Fujiokafibration}. Fujioka's construction is natural, exquisite. What's more difficult is to verify the construction is a fiber bundle. 
\end{remark}

We can also prove that: 
\begin{thm}\label{thmdGH}
Let X be a complete (possibly non-compact), n dimensional Alexandrov space with curvature $\ge -1$, without boundary. Suppose that there exits $r_0$, $0<r_0\le 1$, such that for any $x\in X$, 
\begin{equation}
d_{GH}(B(x,r_0),B(0,r_0))<\delta r_0,
\end{equation}
Where $B(0,r_0)\subset R^m$ for some integer $m\le n$, $\delta \le \delta_m$, $\delta_m$ is a constant only depending on m. Then if $n=m$, there exists a smooth Riemannian manifold $(M,g)$ and a $1\pm \kappa(\delta)$ bi-Lipschitz homeomorphism from $(X,d)\to (M,g)$. If $n>m$, then there exists a smooth Riemannian manifold $(M,g)$, such that there exists a fiber bundle $f:X\to M$ and f is also a $\kappa(\delta)$-almost Lipschitz submersion.
\end{thm}

In fact, we can get a local version. 
\begin{thm}
For any positive integer m, there exists small $\delta_m>0$: Let Y be a compact m-dimensional Alexandrov space with curvature $\ge -1$. For any $\delta<\delta_m$, let
\begin{equation}
S_{\delta}:=\{x\in Y: x \  has\  no \  (m,\delta) \ strainer \}.
\end{equation}
Then for any connected open subset $\Omega $ with compact $\overline{\Omega} \subset Y\backslash S_{\delta}$, there exists a small constant $\epsilon(m,\delta,\Omega,Y)$, for any n $(n>m)$ dimensional Alexandrov space X with curvature $\ge -1$, without boundary. If the Gromov-Hausdorff distance of $X$ and $Y$ satisfy
\begin{equation}
d_{GH}(X,Y)<\epsilon(m,\delta,\Omega,Y),
\end{equation}
Then there exists a subset $\Omega_X \subset X$, and a locally trivial fiber bundle map $f:\Omega_X \to \Omega$, f is also a locally $\kappa(\delta)$ almost Lipschitz submersion. That is, for any $x\in \Omega$, there is a neighborhood $U_x\subset \Omega$, such that for any points $y,z \in U_x$ and any point $\hat{y}, \hat{z}$ with $f(\hat{y})=y,f(\hat{z})=z$, we have 
\begin{equation}
|\frac{|yz|}{|\hat{y}\hat{z}|}- \sin \inf_{\hat{w}}\angle \hat{z}\hat{y}\hat{w} |<\kappa(\delta),
\end{equation}
where the infimum is taken over all $\hat{w} \in f^{-1}(f(\hat{y}))$.
\end{thm}
\begin{remark}
 The above theorem can be proved in a similar way of the proof of Theorem \ref{thmmain}.  The main difference is, for the proof of the above theorem, we use the smoothing method of Theorem 6.1 of \cite{KMS2001Japan} instead of \cite{FIKLN}.
\end{remark}
A good property of Fujioka's construction is: for any $(m,\delta)$ strainer $(a_k,b_k)_{k=1}^m \subset Y$ for p, the bi-Lip map
	\begin{equation}
		\phi:=(|a_1x|,...,|a_mx|): U_p\to R^m.
	\end{equation}
	and the lifting $(\hat{a}_k,\hat{b}_k)_{k=1}^m \subset X_i$ for $\hat{p}$, 
	\begin{equation}
		\hat{\phi}:=(|a_1x|,...,|a_mx|): U_{\hat{p}}\to R^m.
	\end{equation}
	For $x,y \in U_{\hat{p}}$, 
	\begin{equation}\label{intro:Lipclose}
		|\hat{\phi}(y)-\hat{\phi}(x)-(\phi\circ f(y)-\phi\circ f(x))|<\kappa(\delta).
	\end{equation}
	In short, $\phi\circ f$ is Lipschitz closed to $\hat{\phi}$. If the volume condition holds, i.e. the volume of space of directions $>c(\delta)$. Then Perelman \cite{PerelmanAlexandrovII} has proved that the $(\epsilon, \delta)$ non-critical map is a fiber bundle if it's proper. Fujioka defined a $(\epsilon, \delta)$ noncritical map in the generalized sense, in short, maps that Lipschitz close to $(\epsilon,\delta)$ map. Fujioka showed that these general map is also a fiber bundle if it's proper and volume condition holds. 
	
	After the work \cite{PerelmanAlexandrovII}, in the paper \cite{PerelmanMorse}, Perelman introduced "admissible maps", and proved that a noncritical admissible map is a fiber bundle if it's proper, i.e. here Perelman does not need the volume condition. We can call these maps "obtuse chart" for short. Since points $a_1,...,a_m$ with 
	\begin{equation}
		\tilde{\angle} a_i pa_j >\frac{\pi}{2} \ for \ i \neq j
	\end{equation}
	is a typical admissible map. In fact, if we choose such a chart and consider 
	\begin{equation}
		\phi:=(|a_1x|,...,|a_mx|): U_p\to R^m
	\end{equation}
	and the lifting map 
	\begin{equation}
		\hat{\phi}:=(|\hat{a}_1x|,...,|\hat{a}_mx|): U_p\to R^m
	\end{equation}
	$\phi, \hat{\phi}$ also satisfies \eqref{intro:Lipclose}. 
	Fujioka has not chosen these "obtuse charts" to verify that f is a fiber bundle, since he realized that we can't follow Perelman's dimension induction to prove a fiber bundle theorem, since maps that Lipschitz closed to obtuse chart may not obtuse.
	
	Perelman's "admissible map" later generalized by Kapovitch \cite{Kapovitchstability} and Petrunin \cite{petrunin2007semiconcave}, called "semiconcave tight map". If a semiconcave tight map is noncritical and proper, then it's a locally trivial fiber bundle, see e.g. \cite{Yamaguchibundleconjecture}. 
	
	Let us describe our idea. First, we consider the case when the limit space Y is a Riemannian manifold. In this case we can prove that Fujioka's map is a locally trivial fiber bundle. We use "obtuse chart" or semiconcave tight map to verify that f is a locally trivial fiber bundle. Here we carefully analyze the map f constructed by Fujioka. Let $\phi$ be a obtuse distance chart on Y, we just need to verify that $\phi\circ f: X_i \to R^m$ is a fiber bundle. By \eqref{intro:Lipclose}, $\phi\circ f$ is Lipschitz close to the obtuse distance chart $\hat{\phi}:X_i \to R^m$. We can't expect that $\phi\circ f=(g_1,...,g_m)$ is a semiconcave tight chart. In fact, in general, $g_i$ are not semiconcave functions. However, if we choose the $(m,\delta)$ charts with length l, l far less than the injective radius, we can show that 
	\begin{equation} g_i=G_i(dist_{\hat{a}_1},...,dist_{\hat{a}_N},dist_{\hat{p}_1},...,dist_{\hat{p}_s})
	\end{equation}
	Here $G_i$ is smooth and the first partial derivatives of $G_i$ are bounded by C. For a smooth function G with nonnegative first partial derivatives, $G(dist_{x_1},...,dist_{x_l})$ is semiconcave. So we can consider 
	\begin{equation}
		g_i+2C \sum_{k,l} dist_{\hat{a}_k}+dist_{\hat{p}_l}.
	\end{equation}
	they are semiconcave, but the gradient of $h_i$ are not close to $g_i$. Note that since every point of the limit space has $(m,\delta)$ strainer, then we can consider the opposite points $\hat{b}_k,\hat{q}_l$ of $\hat{a}_k, \hat{p}_l$, since 
	\begin{equation}
		Lip(\hat{a}_k+\hat{b}_k), Lip(\hat{p}_l+\hat{q}_l)<100\delta.
	\end{equation}
	Then let 
	\begin{equation}
		Q=2C \sum_{k,l} (dist_{\hat{a}_k}+dist_{\hat{b}_k})+(dist_{\hat{p}_l}+dist_{\hat{q}_l}).
	\end{equation}
	Then
	\begin{equation}
		g_i+Q
	\end{equation}
	are semiconcave functions and also Lipschitz closed to $g_i$, hence $(g_1+Q,...,g_m+Q)$ is a tight map. So $(g_1+Q,...,g_m+Q):X_i\to R^m$ is a locally trivial fiber bundle. But this don't imply that $(g_1,...,g_m)$ is a fiber bundle. So we consider which modifications of tight maps are fiber bundles. We get that if $(h_0,h_1...,h_{m})$ is a tight map, then $(h_1-h_0,...,h_m-h_0):X_i\to R^m$ is a fiber bundle if it's proper. So for the obtuse chart $\hat{\phi}$,  we consider the points $\hat{a}_0$ with 
	\begin{equation}
		\tilde{\angle} \hat{a}_0 \hat{p}a_k>\frac{\pi}{2}, 1\le k\le m.
	\end{equation}
	And choose suitable small $t>0$, 
	\begin{equation}
		h_0=tdist_{a_0}, h_k=g_k+tdist_{a_0}+Q.
	\end{equation}
	Then prove that 
	\begin{equation}
		(h_0,h_1,...,h_m)
	\end{equation}
	is tight, since it's also proper, so it's a fiber bundle map. Then by the property, 
	\begin{equation}
		\phi\circ f=(g_1,...,g_m)=(h_1-h_0,...,h_m-h_0):\hat{U}_p \to R^m
	\end{equation}
	is also a fiber bundle. 
	
	If the limit space Y is not a Riemannian manifold. $(Y,d)$ is just an m dimensional Alexandrov space. And any point has $(m,\delta)$ strainer with length $\ge l$. Then by e.g. \cite{FIKLN} or \cite{KMS2001Japan}, we can smoothing the metric, to get a Riemannian manifold $(M,g)$. And we can prove that (even Y is non-compact, see section 3), there is a $1\pm \tau(\delta)$ bi-Lipschitz homeomorphism 
	\begin{equation}
		F:(Y,d)\to (M,g),
	\end{equation}
	i.e. for any $x,y \in Y$, 
	\begin{equation}
		(1-\tau(\delta))|xy| \le |F(x)F(y)| \le |xy|, \ \tau(\delta) \to 0 \ as \ \delta \to 0.
	\end{equation}
	Let 
	\begin{equation}
		\theta_i: X_i \to Y
	\end{equation}
	be the $\tau_i$ Gromov-Hausdorff approximation, $\tau_i \to 0$. Then $F\circ \theta_i:(X_i,d)\to (M,g)$ satisfy that for any $x,y \in X_i$, 
	\begin{equation}
		||F\circ \theta_i(x)F\circ \theta_i(y)|-|xy||<\tau(\delta)|xy|+\tau_i.
	\end{equation}
	We construct maps $f:X_i \to M$, the construction is a small modification of Fujioka's paper \cite{Fujiokafibration}. We can also get \eqref{intro:Lipclose}. By the above method we described, we can prove that $f:X_i \to M$ is a locally trivial fiber bundle. Then $F^{-1}\circ f:X_i \to Y$ is a locally trivial fiber bundle. However, in order to get the $\kappa(\delta)$-almost Lipschitz submersion, in section 6, we construct another similar bi-Lipschitz homeomorphism $H:(Y,d)\to (M,g)$ and prove that $H^{-1} \circ f:X_i\to Y$ is both a fiber bundle and a $\kappa(\delta)$ almost Lipschitz submersion.

The organization of this paper is as follows: In section 2, we will introduce the tight map and prove a new technical fiber bundle theorem. In theorem 3, we will prove that for any m dimensional  Alexandrov space $(Y,d)$ such that every point has an $(m,\delta)$ strainer with length $0<l\le 1$, there exists a Riemannian manifold $(M,g)$ and a $1\pm \kappa(\delta)$ bi-Lipschitz homeomorphism $F:(Y,d)\to (M,g)$.  And for the proof of Theorem \ref{thmdGH}, we construct a map $g:X\to M$, where $(M,g)$ is a Riemannian manifold. And prove that \eqref{intro:Lipclose} holds for g. In section 4, for the proof of Theorem \ref{thmmain}, we will smooth $(Y,d)$ to get a Riemannian manifold $(M,g)$ and construct a map $f:X_i \to M$ which satisfies \eqref{intro:Lipclose}. In section 5, we will prove that the maps $f:X_i\to M$ in section 4 and $g: X\to M$ are both fiber bundles. In section 6, for $(Y,d)$ and $(M,g)$, we will construct another bi-Lipschitz map $H:(Y,d)\to (M,g)$ and prove that $H^{-1}\circ f:X_i \to Y$ is both a fiber bundle map and an almost Lipschitz submersion.

\textbf{Acknowledgement}: Both of the authors are grateful to Xiaochun Rong, Shicheng Xu and Hongzhi Huang for helpful discussions on fiber bundle theorems several years ago. The first author is also grateful to Huichun Zhang and Xiping Zhu for helpful discussions on Perelman's Morse theorem several years ago.

\textbf{Use of AI}: This paper is all written all by ourselves. And is written in great detail, to the point of being tedious and even verbose, because some parameters are subtle. We discussed with AI for several times. We think that the substantial contribute of AI is that, it made us realize that: Although the components of $\phi\circ f: X_i \to R^m$ is not necessarily semiconcave, by adding distance functions, they can become semiconcave.

\section{tight map and fiber bundle theorems}
For the definition and properties of semiconcave functions, see e.g. \cite{petrunin2007semiconcave}. 

The following property is easy, for reader's convenience, we include a proof below.
\begin{prop}\label{proplipclose}
	Let $f_1,f_2,h_1,h_2$ be semiconcave functions, and suppose that $f_1,f_2,h_1,h_2$ are $L$-Lipschitz. If $Lip(f_i-h_i)<\epsilon, i=1,2$, then 
	\begin{equation}
		|df_1(\nabla f_2)-dh_1(\nabla h_2)|\le L\sqrt{2L\epsilon}+\epsilon L.
	\end{equation}
\end{prop}
	\begin{proof}
		\begin{equation}
			\begin{array}{ll}
				\epsilon|\nabla f_i|
				&\ge d(f_i-h_i)(\nabla f_i)\\
				&=df_i(\nabla f_i)-dh_i(\nabla f_i)\\
				&\ge |\nabla f_i|^2-\langle \nabla f_i, \nabla h_i \rangle.
			\end{array}
		\end{equation}
		Then 
		\begin{equation}
			\langle \nabla f_i, \nabla h_i \rangle \ge |\nabla f_i|^2-\epsilon |\nabla f_i|.
		\end{equation}
		In the same way, we can prove that 
		\begin{equation}
			\langle \nabla f_i, \nabla h_i \rangle \ge |\nabla h_i|^2-\epsilon |\nabla h_i|.
		\end{equation}
		Then by the above two inequalities, 
		\begin{equation}
			\begin{array}{ll}
				\langle \nabla f_i-\nabla h_i, \nabla f_i-\nabla h_i \rangle 
				&=|\nabla f_i|^2+|\nabla h_i|^2-2\langle \nabla f_i, \nabla h_i \rangle\\
				&\le \epsilon(|\nabla h_i|+|\nabla f_i|)\\
				&=2L\epsilon.
			\end{array}
		\end{equation}
		Then
		\begin{equation}
			\begin{array}{ll}
				df_1(\nabla f_2)-dh_1(\nabla h_2)
				&=df_1(\nabla f_2)-df_1(\nabla h_2)+df_1(\nabla h_2)-dh_1(\nabla h_2)\\
				&=df_1(\nabla f_2-\nabla h_2)+d(f_1-h_1)(\nabla h_2)\\
				&\le L|\nabla f_2-\nabla h_2|+\epsilon|\nabla h_2|\\
				&=L\sqrt{2L\epsilon}+\epsilon L.
			\end{array}
		\end{equation}
\end{proof}

Next, we introduce the tight map, the definition is taken from \cite{petrunin2007semiconcave}. Similar maps were first used in \cite{PerelmanAlexandrovII}, \cite{PerelmanMorse}. Then they were modified to nearby this form in \cite{PerelmanDC}. This technique is also used in spaces with curvature bounded above, see \cite{LytchakNaganoGAFA}.
\begin{defn}[\cite{petrunin2007semiconcave}]
Let X be an n dimensional Alexandrov space, $f_0,f_1,...,f_l$ are semiconcave functions on an open subset $\Omega \subset X$. If
\begin{equation}
\sup_{x\in \Omega,i\neq j} \{d_x f_i(\nabla_x f)\}<0\}.
\end{equation}	
In this case the map 
\begin{equation}
F:\Omega \to R^{l+1}, F:x\to (f_0(x),f_1(x),...,f_l(x))
\end{equation}
is called tight. 
A point $x\in \Omega$ is called a critical point of $F$ if $\min_i d_x f_i \le 0$, otherwise the point is called \textbf{noncritical}.
\end{defn}
From the definition, it's easy to see that (see e.g. \cite{petrunin2007semiconcave}): 
\begin{prop}
If $(f_0,f_1,...,f_l)$ is tight in an open subset $\Omega \in X$. Then there exists $\epsilon>0$, such that if $g_0,g_1,...,g_l$ are $\epsilon$-Lipschitz functions, then $(f_0+g_0,f_1+g_1,...,f_l+g_l)$ is also tight in $\Omega$. 
\end{prop}

For tight map, we have the following Morse lemma. See the proof of \cite{PerelmanAlexandrovII}, \cite{PerelmanMorse} or \cite{Kapovitchstability}. See also \cite{petrunin2007semiconcave}.

\textbf{Morse lemma for tight map}. A tight map admits a local splitting in a neighborhood of its noncritical point, and a proper, everywhere tight map is a locally trivial fiber bundle. Namely, if $F:\Omega \to R^{l+1}$ is a tight map and $p$ is a regular point, then there is a neighborhood $\Omega \supset \Omega_p \ni p$, and a homeomorphism
\begin{equation}
	\Upsilon\times F(\Omega_p)\to \Omega_p,
\end{equation}
such that $F\circ h$ coincides with the projection to the second coordinate
\begin{equation}
	\Upsilon \times F(\Omega)\to F(\Omega).
\end{equation}

By the Morse lemma for tight map, we can prove a fiber bundle theorem:
\begin{thm}\label{lemmafi-f0}
	Let $X$ be an m dimensional Alexandrov space with curvature $\ge k$. Let $U\subset M$ be a domain. Let $f_0,f_1,...,f_m:U\subset X \to R$ be semiconcave functions, tight chart. Then $(f_1-f_0,...,f_m-f_0):U \to R^m$ is a fiber bundle if it's proper. 
\end{thm}
\begin{proof}
	Suppose that 
	\begin{equation}\label{lemma<-C}
		\sup_{x\in U,i\neq j} dxf_i(\nabla f_j)<-C<0.
	\end{equation}
	Consider $U\times R$. 
Let a be a sufficiently small number with
\begin{equation}\label{lemmaa<C}
0<a<\frac{C}{2}.
\end{equation}
Consider the functions
	\begin{equation}
		H_i(x,t)=f_i(x)+at, 0\le i \le m.
	\end{equation}
Then 
\begin{equation}\label{lemmanablaHi}
\nabla_x H_i=(\nabla_x f_i,a).
\end{equation}
Then for any $i\neq j$, by \eqref{lemma<-C}, \eqref{lemmaa<C} and \eqref{lemmanablaHi}, we have
	\begin{equation}
\begin{array}{ll}
dH_i(\nabla H_j)&=df_i(\nabla f_j)+a \\
&<a-C\\
&<-\frac{C}{2}\\
&<0.
\end{array}	
\end{equation}
Then 
\begin{equation}
(H_0,...,H_m): U\times R \to R^m
\end{equation}
is a tight map. And for any $(x,s)\in U \times R$, $\xi=(0,1)\in \Sigma_{(x,s)} (U\times R)$ is the direction that $H_i$ all increases by speed $a>0$. 
Then any $(x,s)\in U\times (-\epsilon,\epsilon)$ is a noncritical point of the map $(H_0,...,H_m)$. Then since $(f_1-f_0,...,f_m-f_0)$ is proper, then  we can get that $(H_0,...,H_m)$ is proper. By the Morse lemma for tight map, 
\begin{equation}
(H_0,...,H_m):U\times R \to R^{m+1}
\end{equation}
is a locally trivial fiber bundle. 
Then if we restrict to $R^{m+1}$ with the first component 0, then it's also a fiber bundle. Note that in this case 
\begin{equation}
0=H_0=f_0+at
\end{equation}
and 
\begin{equation}
H_i=f_i+at=f_i-f_0.
\end{equation}
So 
\begin{equation}
(f_1-f_0,...,f_m-f_0): \{(x,t)\in U\times R:t=-\frac{f_0(x)}{a}\} \to \{0\} \times R^m
\end{equation}
is a fiber bundle. Note that $\{(x,t)\in U\times R:t=-\frac{f_0(x)}{a}\} $ is the image of function $t=-\frac{f_0(x)}{a}$, hence homeomorphic to U. Hence we have finished the proof. 
	
\end{proof}
\section{Smoothing non-compact m dimensional Alexandrov spaces} 
Let Y be a complete m dimensional Alexandrov spaces with curvature $\ge -1$, without boundary, such that every point has an $(m,\delta)$ strainer with length $\ge l$, $0<l\le 1$. See \cite{Burago1992ad} for the definition.

We want to smooth Y to get a smooth Riemannian manifold. The smoothing method in \cite{KMS2001Japan} can be used to smooth compact subset of Y. However, since Y is non-compact, if we use the method in \cite{KMS2001Japan} to smooth the whole Y, we get a non-compact Riemannian manifold. But we don't know whether this Riemannian manifold has uniform positive injective radius lower bound (this is important for our proof). So we consider another smoothing result by \cite{FIKLN}. First we list the definition of  quasi-isometry, see e.g. \cite{FIKLN},
\begin{defn}[Definition 3 of \cite{FIKLN}]\label{defnquasiisometry}

Let $X,Y$ be metric spaces, $\epsilon>0$ and $\lambda\ge 1$. A (not necessarily continuous) map $h:X \to Y$ is said to be a $(\lambda,\epsilon)$-quasi-isometry if the image $f(X)$ is an $\epsilon$-net in Y and 
\begin{equation}
	\lambda^{-1}d_X(x,y)-\epsilon<d_Y(f(x),f(y))<\lambda d_X(x,y)+\epsilon
\end{equation}
for all $x,y \in X$, where $d_X$ and $d_Y$ denote the distances in $X$ and $Y$, respectively.
\end{defn}
For this paper, we just consider $(\lambda, \epsilon)$-quasi-isometry with $\lambda, \epsilon$ very small. As pointed in \cite{FIKLN}: If there is a $(\lambda,\epsilon)$ quasi-isometry form X to Y, then there exists a $(\lambda,3\lambda \epsilon)$-quasi-isometry from Y to X. 
\begin{defn}[See e.g. \cite{FIKLN}]
We say that metric spaces X and Y are $(\lambda, \epsilon)$-quasi-isometric if there are $(\lambda,\epsilon)$-quasi-isometries in both direction.
\end{defn}

\begin{thm}\label{thmbilip}
For any positive integer m, there exists a constant $\delta_m$. Let $(Y,d)$ be a complete m dimensional Alexandrov spaces with curvature $\ge -1$,such that every point has an $(m,\delta)$ strainer with length $\ge l>0$, $\delta<\delta_m, l<1$. Then there exists a Riemannian manifold $(M,g)$ with injective radius $\ge \frac{\delta l}{2}$.
And there exists a $1\pm \tau(\delta)$ bi-Lipschitz homeomorphism $F: (Y,d)\to (M,g)$.
\end{thm}
\begin{proof}
\textbf{Step 1, smoothing and construct strainers}	
	
Since for any point $p\in Y$, there exists an $(m,\delta)$ strainer $(a^Y_k,b^Y_k)_{k=1}^m$ with length $\ge l$. Then by \cite{Burago1992ad}, the map 
\begin{equation}
\phi:(|a^Y_1x|,...,|a^Y_mx|):B(p,2\delta l)\to R^m
\end{equation}
is a $1\pm \kappa(\delta)$ bi-Lipschitz homeomorphism onto a domain in $R^m$. Let 
\begin{equation}
r_0=\delta l,
\end{equation}
Then 
\begin{equation}
d_{GH}(B(p,r_0), B(0,r_0))<\kappa(\delta)r_0.
\end{equation}

Then by definition 1 of \cite{FIKLN}, X is $\kappa(\delta)r_0$-close to $R^n$ at scale $r_0$. Then by Theorem 1 of \cite{FIKLN}, there exists constant $C_1(n),C_2(n)$, and a complete m-dimensional Riemannian manifold $(M,g)$ with injective radius
\begin{equation}
 inj_M \ge \frac{r_0}{2}=\frac{\delta l}{2}
\end{equation}
 and the sectional curvature of M satisfies:
\begin{equation}\label{NCsecM}
\begin{array}{ll}
|Sec_M|
&\le C_2\kappa(\delta)r_0r_0^{-3}\\
&=C_2\kappa(\delta)r_0^{-2}.
\end{array}
\end{equation}
Y and M are 
\begin{equation}\label{QuasiYM}
(\lambda,\epsilon):=(1+C_1\kappa(\delta)r_0r_0^{-1}, C_1\kappa(\delta)r_0)=(1+C_1\kappa(\delta),C_1\kappa(\delta)r_0)
\end{equation}
quasi-isometric. 
Then there is map
\begin{equation}
	h_{Y}:(Y,d)\to (M,g)
\end{equation}
By \eqref{defnquasiisometry}, for any $x,y \in Y$, 
\begin{equation}\label{LambdaEpsilon}
	(1+C_1\kappa(\delta))^{-1}|xy|-C_1\kappa(\delta)r_0\le |h_Y(x)h_Y(y)|\le (1+C_1\kappa(\delta))|xy|+C_1\kappa(\delta)r_0.
\end{equation}
For any $\bar{p}\in Y$, consider $(m,\delta)$ strainer $(\bar{a}_k,\bar{b}_k)_{k=1}^m\subset Y$ with length
\begin{equation}
	l_1=\frac{r_0}{8}\le \frac{inj_M}{4}.
\end{equation}
Let 
\begin{equation}
	p=h_Y(\bar{p})\in M, a_k=h_Y(\bar{a}_k) \in M, b_k=h_Y(\bar{b}_k) \in M,1\le k \le m.
\end{equation}
Then for $x\in B(p,R)\subset Y$, by \eqref{LambdaEpsilon},
\begin{equation}\label{NCakhY(x)}
\begin{array}{ll}
|\bar{a}_k x|-|a_kh_Y(x)|
&\le C_1\kappa(\delta)l_1+C_1\kappa(\delta)r_0\\
&\le 10C_1\kappa(\delta)l_1.
\end{array}
\end{equation}
Then by estimate, we can get that for $ B(p,s)\subset M$, $(a_k,b_k)_{k=1}^m\subset M$ is 
\begin{equation}
\delta(s)=C_m(\delta+\sqrt{\kappa(\delta)}+\frac{s}{l_1})
\end{equation} 
strainer. 
Let 
\begin{equation}\label{NCb}
r=(\delta+\sqrt{\kappa(\delta)})r_0,
\end{equation}

then, $(a_k,b_k)_{k=1}^m$, $(\bar{a}_k,\bar{b}_k)_{k=1}^m$ are $(m,\delta_1)$ strainer with length $\ge \frac{l_1}{2}$ for $B(p,r)\subset M$ and $B(\bar{p},R)\subset X$ respectively, here
\begin{equation}\label{NCdelta1}
\delta_1=(\delta+\sqrt{\kappa(\delta)})^{\frac23}.
\end{equation}

\textbf{Step 2, construct $F:Y\to M$}

 We will construct bi-Lipschitz homeomorphism
\begin{equation}
	F:(Y,d)\to (M,g).
\end{equation}
The construction is similar to Fujioka's construction, but in this case it's non-collapsed. 
See also the construction in \cite{Burago1992ad} and \cite{WSSnewproof}.

H is constructed by induction. Let $R=\delta_1^2\cdot l_1$, then $R>>\epsilon$.
Choose maximal $\frac{R}{2}$
-separated points $\{\bar{p}_l\}\subset Y$. Then
\begin{equation}
	R<r.
\end{equation}
Let 
\begin{equation}
p_l=h_Y(\bar{p}_l)\subset M.
\end{equation}

Denote by 
\begin{equation}
	\bar{U}_l:=B(\bar{p}_l,R)\subset Y, \ \lambda\bar{U}_l:=B(\bar{p}_l,\lambda R) \subset Y.
\end{equation}
Consider $(m,\delta)$ strainer $(\bar{\alpha}_k^l,\bar{\beta}_k^l)_{k=1}^m\subset Y$ with length $l_1=\frac{r_0}{8}$. Choose points $\bar{a}_k^l$ ($\bar{b}_k^l$) on a geodesic connecting $p_l$ and $\bar{\alpha}_k^l$($\bar{\beta}_k^l$) with
\begin{equation}
|\bar{a}_k^l\bar{p}_l|,|\bar{b}_k^l\bar{p}_l|=\delta_1 l_1.	
\end{equation} 

Then
\begin{equation}
	\bar{\phi}_l:=(|\bar{a}_1^lx|,...,|\bar{a}_m^lx|): 3\bar{U}_l \subset Y \to R^m
\end{equation}
is a bi-Lipschitz. Denote by
\begin{equation}
	U_l:=B(p_l,R)\subset Y, \ \lambda U_l:=B(p_l,\lambda R) \subset Y.
\end{equation}
Let 
\begin{equation}
a_k=h_Y(\bar{a}_k), b_k=h_Y(\bar{b}_k),1\le k \le m.
\end{equation}
Then by Step 1, Hence, $(a^l_k,b^l_k)_{k=1}^m$, $(\bar{a}^l_k,\bar{b}^l_k)_{k=1}^m$ are $(m,\delta_1)$ strainer with length $\ge \frac{l_1}{2}$ for $B(p_l,R)\subset M$ and $B(\bar{p}_l,R)\subset X$ respectively.
\begin{equation}
	\phi_l=(|a_1^lx|,...,|a_m^lx|): 3U_l \subset M \to R^m.
\end{equation}
Define 
\begin{equation}\label{H1def}
	F_1:=\phi_1^{-1}\circ \bar{\phi}_1: \bar{U}_1\to M.
\end{equation}
If $F_{j-1}$ has been defined on $\cup_{k=1}^{j-1}\bar{U}_k$, then $F_j$ can be defined on $\cup_{k=1}^{j}\bar{U}_k$ as follows:
\begin{equation}\label{defHj}
	F_j:=\begin{cases}
		&\phi_j^{-1}\circ \bar{\phi}_j, \ if \ x\in \bar{U}_j\\
		&F_{j-1}, \ if \ x\in \cup_{k=1}^{j-1}\bar{U}_k\backslash 2\bar{U}_j.\\
		&\phi_j^{-1}(\bar{\chi}_j\bar{\phi}_j(x)+(1-\bar{\chi}_j)\phi_j \circ F_{j-1})) \ if \ x\in \cup_{k=1}^{j-1}\bar{U}_k\cap (2\bar{U}_j\backslash \bar{U}_j).
	\end{cases}
\end{equation}
Where 
\begin{equation}
\chi_j(x)=\chi_j(\frac{|\bar{p}_jx|}{R}),
\end{equation}
$\chi_j(s)$ is a smooth function on $[0,2)$, $\chi_j(s)=1$ for $s\in [0,1]$, $0\le \chi_j(s)\le 1$ and $\chi_j(s)$ has compact support in $[0,2)$, $|\chi_j'(s)|\le L$. 
Eventually, we can define 
\begin{equation}
	F:   Y \to M.
\end{equation}

\textbf{Step 3, estimate $|F(x)h_Y(x)|$}

For any $x\in Y$, note that only those $\bar{p}_k$ with $|\bar{p}_kx|\le 2R$ contribute to the construction of $F(x)$. Since Y has curvature $\ge -1$, these $\bar{p}_k$ are $\frac12 R$-separated, and the volume of $B(\bar{p}_k,R)$ is $1\pm \kappa(\delta)$ bi-Lip close to the volume of R ball in the Hyperbolic space. \textbf{Then the number of these $\bar{p}_k$ is bounded by a constant $N_{cover}$.} For this point x, let 
\begin{equation}
	j_1=\min\{k,x\in 2\bar{U}_k\}.
\end{equation}
Suppose that 
\begin{equation}
	F_{j_1}(x),F_{j_2}(x),...,F_{j_{N_x}(x)}=F(x)
\end{equation}
are constructed successively for some $N_x\le N_{cover}$.

\begin{equation}\label{H1(x)F(x)}
	\begin{array}{ll}
		|F_{j_1}(x)h_Y(x)|&=|\phi_{j_1}^{-1}\circ \bar{\phi}_{j_1}(x) h_Y(x)|\\
		&\le 2|\bar{\phi}_{j_1}(x)-\phi_{j_1}\circ h_Y(x)|\\
		&\le 100C_1\sqrt{m}\kappa(\delta)l_1\\
	
	\end{array}
\end{equation}
The last inequality is by \eqref{NCakhY(x)}. 
Now suppose that 
\begin{equation}\label{Hjskappa5}
	|F_{j_s}(x)h_Y(x)|\le C_s\sqrt{m}\kappa(\delta)l_1
\end{equation}
 If $F_{j_{s+1}}=\phi_{j_{s+1}}\circ \bar{\phi}_{j_{s+1}}^{-1}$. By the same argument as above, we can prove that 
\begin{equation}\label{phiphi-F(x)}
	|\phi_{j_{s+1}}\circ \bar{\phi}_{j_{s+1}}^{-1}(x)h_Y(x)|\le 100C_1\sqrt{m}\kappa(\delta)l_1.
\end{equation}
If
\begin{equation}
F_{j_{s+1}}(x)=\phi_{j_{s+1}}^{-1}(\bar{\chi}_{j_{s+1}}\bar{\phi}_{j_{s+1}}(x)+(1-\bar{\chi}_{j_{s+1}})\phi_{j_{s+1}} \circ F_{j_s})(x) 
\end{equation}
We write j instead of $j_{s+1}$ for simplicity.
\begin{equation}
	\begin{array}{ll}
		|F_j(x)h_Y(x)|
		&=|\phi_j^{-1}(\bar{\chi}_j\bar{\phi}_j(x)+(1-\bar{\chi}_j)\phi_j \circ F_{j_s})(x) h_Y(x)|\\
		&\le 2|\bar{\chi}_j\bar{\phi}_j(x)+(1-\bar{\chi}_j)\phi_j \circ F_{j_s}(x)-\phi_j\circ h_Y(x)|\\
		&\le2\bar{\chi}_j(x) |\bar{\phi}_j(x)-\phi_j\circ h_Y(x)|
		+2(1-\bar{\chi}_j(x))|\phi_j\circ F_{j_s}(x)-\phi_j\circ h_Y(x)|\\
		&\le 200C_s \sqrt{m} \kappa(\delta)l_1.
	\end{array}
\end{equation}
The last inequality is by \eqref{Hjskappa5}.
Since the number of steps is less than $N_{cover}$, then finally we can prove that 
\begin{equation}\label{H(x)h_Y(x)}
	|F(x)h_Y(x)|\le C_m \kappa(\delta)l_1.
\end{equation}

\textbf{Step 4,
	We claim that $F$ is a locally $1\pm \kappa(\delta)$ bi-Lipschitz homeomorphism onto its image in $M$.}

Moreover, for any $(m,\delta_1)$ strainer $(\bar{a}_k,\bar{b}_k)_{k=1}^m \subset Y$ with length $\delta_1 l_1$
and  $(m,\delta_1))$ strainer $(a_k,b_k)_{k=1}^m \subset Y$ with length $\delta_1 l_1$, 
\begin{equation}
a_k=h_Y(\bar{a}_k),b_k=h_Y(\bar{b}_k),1\le k \le m.
\end{equation}
Denote by 
\begin{equation}
\bar{\phi}(x):=(|\bar{a}_1x|,...,|\bar{a}_mx|): Y \to R^m
\end{equation}
and 
\begin{equation}
\phi(x):=(|a_1x|,...,|a_mx|): M \to R^m
\end{equation}
For any $y,z\in Y$ with $|yz|$ small, we have 
\begin{equation}\label{NCbilipH}
|\bar{\phi}(z)-\bar{\phi}(y)-(\phi\circ F(y)-\phi\circ F(x))|<\eta(\delta)|xy|
\end{equation}
We first prove this for $\phi_j,\bar{\phi}_j, H_j$. 
 
 For $x\in \bar{U}_{j_1}$.  
 \begin{equation}
 F_{j_1}(x)=\phi_{j_1}^{-1}\circ\bar{\phi}_{j_1}(x).
 \end{equation}
 $F_{j_1}$ is $1\pm \kappa(\delta)$ bi-Lipschitz on $B(\bar{p}_{j_1},R)$ and
 \begin{equation} 
 \phi_{j_1}\circ F_{j_1}(x)=\bar{\phi}_{j_1}(x).
 \end{equation}
 By the next step, we will prove that $j_1$ holds for \eqref{NCbilipH}.
 Suppose that $F_{j_s}$ is locally $1\pm \kappa(\delta)$ bi-Lipschitz and $j_s$ holds for \eqref{NCbilipH}. If $x\in \cup_{k=1}^{j_s}\bar{U}_k\cap (2\bar{U}_{j_{s+1}}\backslash \bar{U}_{j_{s+1}})$, then
 \begin{equation}
 F_{j_{s+1}}(x)=\phi_{j_{s+1}}^{-1}[\chi\cdot \bar{\phi}_{j_{s+1}}+(1-\chi)\cdot \phi_{j_{s+1}}\circ F_{j_s}(x)]
 \end{equation}
Then for $y,z$ close to x, we have 
\begin{equation}
\begin{array}{ll}
&\phi_{j_{s+1}}\circ F_{j_{s+1}}(z)-\phi_{j_{s+1}}\circ F_{j_{s+1}}(y)-(\bar{\phi}_{j_{s+1}}(z)-\bar{\phi}_{j_{s+1}}(y))\\

&=(\chi(z)-1)[\bar{\phi}_{j_{s+1}}(z)-\bar{\phi}_{j_{s+1}}(y)-(\phi_{j_{s+1}}\circ F_{j_s}(z)-\phi_{j_{s+1}}\circ F_{j_s}(y))]\\
&+[\chi(z)-\chi(y)](\bar{\phi}_{j_{s+1}}(y)-\phi_{j_{s+1}}\circ F_{j_s}(y)).\\
\end{array}
\end{equation}
For $\phi_{j_{s+1}}, \bar{\phi}_{j_{s+1}}$, by \eqref{H(x)h_Y(x)} and \eqref{NCakhY(x)}, we have 
\begin{equation}
\begin{array}{ll}
||\bar{a}_k^{s+1}y|-|a_k^{s+1}F_{j_s}(y)|
&\le |\bar{a}_k^{s+1}y|-|a_k^{s+1}h_Y(y)|+|h_Y(y)F_{j_s}(y)|\\
&<7C_1\kappa(\delta)\delta_1l_1+C_m \kappa(\delta)l_1\\
&\le 2C_m \kappa(\delta)l_1.
\end{array}
\end{equation}
Since 
\begin{equation}
|\chi(z)-\chi(y)|<\frac{L}{R}|yz|
\end{equation}
Since 
\begin{equation}
\delta_1=b^{\frac23}=(\delta+\sqrt{\kappa(\delta}))^{\frac23}.
\end{equation}
\begin{equation}
\begin{array}{ll}
\frac{\kappa(\delta)r_0}{R}
=\frac{\kappa(\delta)r_0}{\delta_1^2r_0}
=\frac{\kappa(\delta)}{\delta_1^2}\le \kappa^{\frac13}(\delta).
\end{array}
\end{equation}
By the above three inequalities, we have 
\begin{equation}
|[\chi(z)-\chi(y)](\bar{\phi}_{j_{s+1}}(y)-\phi_{j_{s+1}}\circ F_{j_s}(y))|<C_m \kappa^{\frac13}(\delta)|yz|.
\end{equation}

\textbf{Step 5}
\textbf{In this step, for simplicity, we write $F_j$ instead of $F_{j_s}$. }
\begin{equation}
	\begin{array}{ll}
		\bar{\phi}(y)-\bar{\phi}(x)
		&=(|\bar{a}_1y|-|\bar{a}_1x|,...,|\bar{a}_my|-|\bar{a}_mx|)\\
		&=(-\cos \tilde{\angle} a_1xy|xy|+o(|xy|),...-\cos \tilde{\angle}a_mxy |xy|+o(|xy|))
	\end{array}
\end{equation}
\begin{equation}
	\begin{array}{ll}
		&\phi \circ F_j(y)-\phi\circ F_j(x)\\
		&=(|a_1 F_j(y)|-|a_1F_j(x)|,...,|a_m F_j(y)|-|a_mF_j(x)|)\\
&=(-\cos \tilde{\angle} a_1F_j(x)F_j(y)|F_j(x)F_j(y)|+o(|F_j(x)F_j(y)|),...,\\
&-\cos \tilde{\angle} a_mF_j(x)F_j(y)|F_j(x)F_j(y)|+o(|F_j(x)F_j(y)|)).
	\end{array}
\end{equation}

By the above two inequalities, \eqref{NCbilipH} is  equivalent to prove that
\begin{equation}\label{NCequivalent}
	|\cos \angle a_k F_j(x)F_j(y)\frac{|F_j(x)F_j(y)|}{|xy|}-\cos \angle \bar{a}_k xy|<\kappa(\delta).
\end{equation}
Note that since we have assumed that \eqref{NCbilipH} holds for $\phi_j,F_j$, then for $1\le k \le m$, 
\begin{equation}\label{NCholdsforphijfj}
	|\cos \angle a^j_k F_j(x)F_j(y)\frac{|F_j(x)F_j(y)|}{|xy|}-\cos \angle a^j_k xy|<\kappa(\delta).
\end{equation}

Since $(a_k,b_k)_{k=1}^m$ and $(a_k^j,b_k^j)_{k=1}^m$ are $(m,\delta_1)$ strainers, by e.g.\cite{Burago1992ad}, we have  
\begin{equation}\label{NCakfjchaijie}
	|\cos \angle a_k F_j(x)F_j(y)-\sum_{l=1}^m \cos \angle a_kF_j(x)a_l^j \cos \angle a_l^j F_j(x)F_j(y)|<\kappa(\delta).
\end{equation}
Since $(\bar{a}_k,\bar{b}_k)_{k=1}^m$ and $(\bar{a}_k^j,\bar{b}_k^j)_{k=1}^m$ are $(m,\delta_1)$ strainers, by e.g.\cite{Burago1992ad} (with a small modification), we have 
\begin{equation}\label{NChatakxchaijie}
	|\cos \angle \bar{a}_k xy-\sum_{l=1}^m\cos \bar{a}_k x \bar{a}^j_l \cos \bar{a}^j_l xy|<\kappa(\delta).
\end{equation}
By \eqref{H(x)h_Y(x)}, we know that 
\begin{equation}
	||a_k F_j(x)|-|\bar{a}_k x||<C_m \kappa(\delta) r_0,
\end{equation}
then since the following two real angles and comparison angles differ by at most $\kappa(\delta)$, then
\begin{equation}\label{NCangleclose}
	|\angle a_k f_j(x)a_l^j-\angle \bar{a}_k x \bar{a}_l^j|<\kappa(\delta).
\end{equation}
Then by \eqref{NChatakxchaijie},\eqref{NCakfjchaijie}, \eqref{NCholdsforphijfj} and \eqref{NCangleclose},
\eqref{NCequivalent} holds.
Hence \eqref{NCbilipH} holds.
\end{proof}

Next, we begin the proof of Theorem \ref{thmdGH}. We first construct the map.

\begin{proof}
Let X be a complete (possibly non-compact), n dimensional Alexandrov space with curvature $\ge -1$. Suppose that there exits $r_0>0$ such that for any $x\in X$, 
\begin{equation}
	d_{GH}(B(x,r_0),B(0,r_0))<\delta r_0,
\end{equation}
Where $B(0,r_0)\subset R^m$ for some integer $m\le n$. 

\textbf{Step 1, strainers}
For any $x\in X$, since 
\begin{equation}
d_{GH}(B(x,r_0),B(0,r_0))<\delta r_0. 
\end{equation}
Then by Theorem 1 of \cite{FIKLN}, there exists constant $C_1(m),C_2(m)$, and a complete m-dimensional Riemannian manifold $(M,g)$ with injective radius
\begin{equation}
	inj_M \ge \frac{r_0}{2}.
\end{equation}
and the sectional curvature of M satisfies:
\begin{equation}\label{NCsecM}
	\begin{array}{ll}
		|Sec_M|
		&\le C_2\delta r_0\cdot r_0^{-3}\\
		&=C_2\delta r_0^{-2}.
	\end{array}
\end{equation}
X and M are 
\begin{equation}\label{QuasiYM}
	(\lambda,\epsilon):=(1+C_1\delta r_0r_0^{-1}, C_1\delta r_0)=(1+C_1\delta,C_1\delta r_0)
\end{equation}
quasi-isometric. 
Then by definition \ref{defnquasiisometry}, there is map
\begin{equation}
	h_{M}:(M,g)\to (X,d)
\end{equation}
such that for any $x,y \in M$, 
\begin{equation}\label{Colambdaepsilon}
\lambda^{-1}|xy|-\epsilon\le |h_M(x)h_M(y)|\le \lambda |xy|+\epsilon.
\end{equation}
For any $x \in M$, let $e_1,...,e_m\in T_xM$ be a unit orthogonal basis, for $l<\frac{r_0}{4}$, let 
\begin{equation}\label{M1akbk}
	a_k:=\exp_x{le_k},\ b_k=\exp_x(-le_k).
\end{equation}

Let $K=C_2\delta r_0^{-2}$, then $|Sec_M|\le K$. Then $(a_k,b_k)_{k=1}^m$ is a $\delta_1$ strainer with length $l-r$, for points in $B(x,r)$, where 
\begin{equation}\label{dGHdelta1}
\begin{array}{ll}
\delta_1&=C(Kl^2+\frac{r}{l})\\
&=C(C_2\delta \frac{l^2}{r_0^2}+\frac{r}{l}).
\end{array}
\end{equation}

For $y=h_M(x)\in X$, let 
\begin{equation}
\hat{a}_k=h_M(a_k),\hat{b}_k=h_M(b_k),1\le k \le m.
\end{equation}
Then by \eqref{Colambdaepsilon},

\begin{equation}
	||a_kb_k|-|\hat{a}_k\hat{b}_k||,||a_ka_j|-|\hat{a}_k\hat{a}_j||,
	||b_kb_j|-|\hat{b}_k\hat{b}_j||,
	||a_kb_j|-|\hat{a}_k\hat{b}_j||
<C_3(m)\delta r_0.
\end{equation}
And 
\begin{equation}
||\hat{a}_ky|-|a_kx||\le 10C_1\delta r_0
\end{equation}
Then $(\hat{a}_k,\hat{b}_k)_{k=1}^m$ is an $(m,\delta_2)$ strainer for $B(y,r)$ with 
\begin{equation}\label{dGHdelta2}
\delta_2=C(\max\{1,K\}l^2+\sqrt{\frac{\delta r_0}{l}}+\frac{r}{l}).
\end{equation}
For our later use, we should choose $r, l$ satisfying that as $\delta \to 0$, 
\begin{equation}
  r>>\epsilon,\frac{r}{l}\to 0,\frac{\delta r_0}{l}\to 0, l\to 0
\end{equation}

Suppose that 
\begin{equation}
l=\delta^a r_0,r=\delta^b r_0, a<b<1.
\end{equation}
then let 
\begin{equation}
\frac{r}{l}\ge \delta \frac{l^2}{r_0^2},\ \frac{r}{l}\ge \sqrt{\frac{\delta r_0}{l}}.
\end{equation}
Then 
\begin{equation}
2b-a \le 1.
\end{equation}
So we choose 
\begin{equation}
a=\frac16, b=\frac12.
\end{equation}

\textbf{Step 2, construction}

Then they are both $(m, C_m\delta^{\frac13})$ strainers for $B(x,\sqrt{\delta}r_0)\subset M$ and $B(y,\sqrt{\delta}r_0)$ with length $l=\delta^{\frac16}r_0$.
Let 
\begin{equation}
\delta_3=C_m \delta^{\frac13}
\end{equation}
and 
\begin{equation}\label{CR}
R=(\delta_3)^2 l=C_m^2 \delta^{\frac56}r_0.
\end{equation}
Choose maximal $\frac{R}{2}$ -separated net $\{p_k\}$ in $M$ and let 
\begin{equation}
\hat{p}_k=h_M(p_k)\in X.
\end{equation}
Denote by
\begin{equation}
	U_l:=B(p_l,R)\subset M, \ \lambda U_l:=B(p_l,\lambda R) \subset M.
\end{equation}

Consider $(m,\delta_3)$ strainer $(a_k^l,b_k^l)_{k=1}^m\subset M$ with length $\delta_3 l$
\begin{equation}
	\phi_l=(dist_{a_1^l},...,dist_{a_m^l}): 3U_l \subset M \to R^m.
\end{equation}

Denote by 
\begin{equation}
	\hat{U}_l:=B(\hat{p}_l,R)\subset X, \ \lambda\hat{U}_l:=B(\hat{p}_l,\lambda R) \subset X.
\end{equation}
Consider $(m,\delta_3)$ strainer $(\hat{a}_k^l,\hat{b}_k^l)_{k=1}^m\subset X$ with length $l$

Denote by
\begin{equation}
	\hat{\phi}_l:=(dist_{\hat{a}_1^l},...,dist_{\hat{a}_m^l}): 3\hat{U}_l \subset X \to R^m.
\end{equation}

Define 
\begin{equation}\label{H1def}
	g_1:=\phi_1^{-1}\circ \hat{\phi}_1: \hat{U}_1\to M.
\end{equation}
If $g_{j-1}$ has been defined on $\cup_{k=1}^{j-1}\hat{U}_k$, then $F_j$ can be defined on $\cup_{k=1}^{j}\hat{U}_k$ as follows:
\begin{equation}\label{defgj}
	g_j:=\begin{cases}
		&\phi_j^{-1}\circ \hat{\phi}_j, \ if \ x\in \bar{U}_j\\
		&g_{j-1}, \ if \ x\in \cup_{k=1}^{j-1}\hat{U}_k\backslash 2\hat{U}_j.\\
		&\phi_j^{-1}(\chi_j\hat{\phi}_j(x)+(1-\chi_j)\phi_j \circ g_{j-1})) \ if \ x\in \cup_{k=1}^{j-1}\hat{U}_k\cap (2\hat{U}_j\backslash \hat{U}_j).
	\end{cases}
\end{equation}
Where 
\begin{equation}
	\chi_j(x)=\chi_j(\frac{|\hat{p}_jx|}{R}),
\end{equation}
$\chi_j(s)$ is a smooth function on $[0,2)$, $\chi_j(s)=1$ for $s\in [0,1]$, $0\le \chi_j(s)\le 1$ and $\chi_j(s)$ has compact support in $[0,2)$, $|\chi_j'(s)|\le L$. 
Eventually, we can define 
\begin{equation}
	g:   X \to M.
\end{equation}

\textbf{Step 3, for $x\in X$, estimate $|xh_M g(x)|$.}
For a fixed $x\in X$, only those $\phi_l,\hat{\phi}_l$ with $|x \hat{p}_l|\le 2R$ contribute to $g$. Consider the set 
\begin{equation}
l_x:=\{l: |\hat{p}_lx|\le 2R\}.
\end{equation}
There exists $y\in M$ with 
\begin{equation}
|h_M(y)x|\le \epsilon.
\end{equation}
Then for $l\in l_x$, 
\begin{equation}
\begin{array}{ll}
|yp_l|
&\le (1+2\lambda)|h_M(y)\hat{p}_l|+\epsilon\\
&\le (1+2\lambda)|x\hat{p}_l|+3\epsilon\\
&\le \frac52 R.
\end{array}
\end{equation}
Since $p_l$ are $\frac{R}{2}$ separated. And by \eqref{NCsecM}, 
\begin{equation}
|Sec_M|\le C_2(m)\delta r_0^{-2}.
\end{equation}
The number of $\frac{R}{2}$-separated points in $B(y,\frac{5R}{2})$ is bounded by $N_{cover}$, $N_{cover}$ only depends on m, not depend on $\delta, r_0$. To see this, by Scaling, consider $r_0^{-1}M$, then 
\begin{equation}
|Sec_{r_0^{-1}M}|\le \delta.
\end{equation}
Then $p_l$ are $\frac{R}{2r_0}<<1$ separated points in $B(y,\frac{5R}{2r_0})$. This is bounded by some constant $N_{cover}$ not depending on $\delta, r_0$.

Since $h_M(M)$ is $\epsilon$-dense in $X$, then there exists $y\in M$, such that 
\begin{equation}
|h_M(y)x|<\epsilon.
\end{equation}
By \eqref{Colambdaepsilon},
\begin{equation}
\begin{array}{ll}
|h_M g_1(x)\ x|
&=|h_M\circ \phi_1^{-1}\hat{\phi}_1 (x)\ x|\\
&\le |h_M\circ \phi_1^{-1}\hat{\phi}_1 (x)\ h_M(y)|+\epsilon\\
&\le \lambda |\phi_1^{-1}\hat{\phi}_1(x)y|+2\epsilon\\
&\le 2|\hat{\phi}_1(x)\phi_1(y)|+2\epsilon\\
&\le C_4(m)\delta r_0.
\end{array}
\end{equation}
The last inequality is by
\begin{equation}\label{Cak1y-hatak1x}
\begin{array}{ll}
||\hat{a}_k^1x|-|a_k^1 y||
&=||h_M(a^1_k)x|-|a_k^1y||\\
&\le ||h_M(a^1_k)h_M(y)|-|a_k^1y||+|h_M(y)x|\\
&\le (\lambda-1)|a_k^1 y|+\epsilon\\
&\le C_5(m)\delta r_0.
\end{array}
\end{equation}
Suppose that for $g_{j-1}$, the following holds:
\begin{equation}\label{Cgj-1}
|x h_M g_{j-1}(x)|<C_{j-1}(m) \delta r_0.
\end{equation}
We then consider $g_j$. If $x \in 2\hat{U}_j$, then $g_j=\phi_j\circ \hat{\phi}_j^{-1}$, then by the same argument as above, 
\begin{equation}
|h_M\circ \phi_j\circ \hat{\phi}_j^{-1}(x)\ x|\le C_4(m)\delta r_0.
\end{equation}
If $x\in \cup_{k=1}^{N-1} \hat{U}_k\cap (2\hat{U}_j\backslash \hat{U}_j)$, by \eqref{defgj}, 
\begin{equation}
g_j(x)=\phi_j^{-1}(\chi_j\hat{\phi}_j(x)+(1-\chi_j)\phi_j \circ g_{j-1})).	
\end{equation}
There exists $y\in M$,
\begin{equation}\label{ChMyx<epsilon}
|h_M(y)x|<\epsilon.
\end{equation}
Then
\begin{equation}
\begin{array}{ll}
|h_M g_j(x)\ x|
&\le |h_M g_j(x)h_M(y)|+\epsilon\\
&\le 2|g_j(x)y|+2\epsilon\\
&\le 4|\chi_j\cdot \hat{\phi}_j(x)+(1-\chi_j)\phi_j\circ g_{j-1}(x)-\phi_j(y)|+2\epsilon\\
\end{array}
\end{equation}
By the same arguments as \eqref{Cak1y-hatak1x}, we have 
\begin{equation}
|\hat{\phi}_j(x)-\phi_j(y)|<C_5(m)\sqrt{m}\delta r_0.
\end{equation}

By \eqref{Cgj-1} and \eqref{ChMyx<epsilon}, we have
\begin{equation}
|h_Mg_{j-1}(x)h_M(y)|\le C_{j-1}(m)\delta r_0+\epsilon.
\end{equation}
Then
\begin{equation}
	\begin{array}{ll}
		|\phi_j\circ g_{j-1}(x)-\phi_j(y)|
		&\le 2|g_{j-1}(x)y|\\
		&\le 4|h_Mg_{j-1}(x)h_M(y)|+2\epsilon\\
		&\le C_6(m)\delta r_0.
	\end{array}
\end{equation}
Then 
\begin{equation}
|h_M g_j(x) x|\le C_m \delta r_0.
\end{equation}

\textbf{Step 4}

We claim that for any $(m,\delta_3)$ strainer $(a_k,b_k)_{k=1}^m\subset M$ with length $\delta_3 l$, 
	\begin{equation}
		\phi(x):=(|a_1x|,...,|a_mx|):M \to R^m
	\end{equation} 
	and 
	\begin{equation}
		\hat{a}_k:=h_M(a_k), \hat{b}_k:=h_M(b_k),
	\end{equation}
	\begin{equation}
		\hat{\phi}(x):=(|\hat{a}_1x|,...,|\hat{a}_mx|):X\to R^m.
	\end{equation}
satisfy
	\begin{equation}\label{CLipclose}
|\phi\circ g(y)-\phi\circ g(x)-(\hat{\phi}(y)-\hat{\phi}(x))|<\kappa(\delta)|xy|.
	\end{equation}
We first prove that this inequality holds for $\phi_j, g_j$. Since $g_1=\phi_1^{-1}\circ \hat{\phi}_1$, it's trivial. Suppose that \eqref{CLipclose} holds for $g_{j-1}$. Then by \eqref{defgj}, we have 
\begin{equation}
\phi_j\circ g_j=\chi_j\hat{\phi}_j+(1-\chi_j)\phi_j \circ g_{j-1}
\end{equation}
Then 
\begin{equation}\label{Cphijgjy-x}
\begin{array}{ll}
&\phi_j\circ g_j(y)-\phi_j\circ g_j(x)-(\hat{\phi}_j(y)-\hat{\phi}_j(x))\\
&=(\chi_j(y)-1)[\hat{\phi}_j(y)-\hat{\phi}_j(x)-(\phi_j\circ g_{j-1}(y)-\phi_j\circ g_{j-1}(x))]\\
&+(\chi_j(y)-\chi_j(x))(\hat{\phi}_j(x)-\phi_j\circ g_{j-1}(x))
\end{array}
\end{equation}
By induction hypothesis, 
\begin{equation}\label{Chypogj-1}
|\hat{\phi}_j(y)-\hat{\phi}_j(x)-(\phi_j\circ g_{j-1}(y)-\phi_j\circ g_{j-1}(x))|<\kappa(\delta)|xy|.
\end{equation}
Since 
\begin{equation}
|\chi_j(y)-\chi_j(x)|<\frac{L}{R}|xy|
\end{equation}
and 
\begin{equation}
|\hat{\phi}_j(x)-\phi_j\circ g_{j-1}(x)|\le C_m \delta r_0.
\end{equation}
Then by \eqref{CR}, we have 
\begin{equation}
\begin{array}{ll}
\frac{\delta r_0}{R}
=\frac{\delta r_0}{C_m^2 \delta^{\frac56}r_0}
\le \frac{\delta^{\frac16}}{C_m^2}.
\end{array}
\end{equation}
\begin{equation}\label{Cchiy-x}
\begin{array}{ll}
|(\chi_j(y)-\chi_j(x))(\hat{\phi}_j(x)-\phi_j\circ g_{j-1}(x))|
&\le \frac{LC_m \delta r_0}{R}|xy|\\
&\le \kappa(\delta)|xy|.
\end{array}
\end{equation}
Then by \eqref{Cgj-1}, \eqref{Cchiy-x} and \eqref{Cphijgjy-x}, we have 
\begin{equation}
|\phi_j\circ g_j(y)-\phi_j\circ g_j(x)-(\hat{\phi}_j(y)-\hat{\phi}_j(x))|<\kappa(\delta)|xy|.
\end{equation}
For general $\phi$, note that by the first variation formula, \eqref{CLipclose} is equivalent to prove that 
\begin{equation}\label{C-cos}
|-\cos \tilde{\angle} a_kg(x)g(y) \frac{|g(x)g(y)|}{|xy|}+\cos \tilde{\angle} \hat{a}_k xy |<\kappa(\delta).
\end{equation}
Note that since here there exists $(m,\delta_3)$ strainer for x with length l, and $(a_k,b_k)_{k=1}^m$ are just $(m,\delta_3)$ strainers with length $\delta_3l$, then 
\begin{equation}
|\tilde{\angle} \hat{a}_kxy-\angle \hat{a}_kxy|<\kappa(\delta)
\end{equation}
By the same reason, 
\begin{equation}
|\tilde{\angle} a_k g(x)g(y)-\angle a_k g(x)g(y)|<\kappa(\delta)|xy|.
\end{equation}
and 
\begin{equation}
|\angle a_k g(x)a_k^j-\tilde{\angle} a_k g(x)a_k^j|<\kappa(\delta),  \ |\angle \hat{a}_k x\hat{a}_k^j-\tilde{\angle} \hat{a}_k x \hat{a}_k^j|<\kappa(\delta)
\end{equation}
Since 
\begin{equation}\label{C1}
|\cos \angle  a_k g(x)g(y)-\sum_{j=1}^m \cos \angle a_k g(y)a_k^j \cos \angle a_k^j g(x)g(y)|<\kappa(\delta).
\end{equation}
and 
\begin{equation}\label{C2}
|\cos \angle \hat{a}_k xy-\sum_{j=1}^m \cos \angle \hat{a}_k x\hat{a}_k^j \cos \angle \hat{a}_k^j xy|<\kappa(\delta).
\end{equation}
Note that since 
\begin{equation}
||a_ka_k^j|-|\hat{a}_k \hat{a}_k^j||<C_m \delta r_0<<|a_kf(x)|,|a_k^j f(x)|,|\hat{a}_kx|, |\hat{a}_k^j x|,
\end{equation}
Then 
\begin{equation}\label{C3}
|\tilde{\angle}\hat{a}_k x \hat{a}_k^j-\tilde{\angle} a_k f(x) a_k^j|<\kappa(\delta)
\end{equation}
Note that \eqref{C-cos} holds for $a_k^j,\hat{a}_k^j$ instead for $a_k,\hat{a}_k$. Then by \eqref{C1},\eqref{C2} and \eqref{C3}, \eqref{C-cos} holds. Then \eqref{CLipclose} holds.
\begin{remark}
\textbf{To finish the proof of \ref{thmdGH}, see the proofs in section 5 and Theorem \ref{thm62} in section 6.}
\end{remark}

\end{proof}

\section{Collapsing, construct a map}
In this section, we will consider collapsing case. We will construct the map for Theorem \ref{thmmain}.

\begin{thm}
	Let $X_i$ be a compact, n dimensional Alexandrov space with curvature $\ge -1$. Suppose that $X_i$ Gromov-Hausdorff converge to an $m$ dimensional Alexandrov space Y, and every point of $Y$ is an $(m,\delta)$ point with length $l$, $0<l\le 1$. Then for i large, there exists a fiber bundle map $f:X_i \to Y$.
\end{thm}
\begin{proof}
\textbf{Step 1, smoothing and lifting.}

By Theorem 1 of \cite{FIKLN}, Theorem \ref{thmbilip} and Step 1 in the proof of Theorem \ref{thmdGH} in the above section, there exist $C(m)$ and a smooth Riemannian manifold $(M,g)$, the injective radius and sectional curvature satisfying
\begin{equation}
inj_M \ge \frac{\delta l}{2},\ |Sec_M| \le C(m) \frac{\kappa(\delta)}{\delta^2l^2} 
\end{equation}
And there is a $1\pm \tau(\delta)$ bi-Lipschitz homeomorphism:
\begin{equation}\label{YtoMbilip}
	F:(Y,d)\to (M,g)
\end{equation}
such that 
\begin{equation}
	(1-\tau(\delta))|xy| \le |F(x)F(y)| \le (1+\tau(\delta))|xy|.
\end{equation}
Consider the Gromov-Hausdorff $\tau_i$-approximation $\theta_i:X_i \to Y$. Then 
\begin{equation}
	F\circ \theta_i: X_i \to M
\end{equation}
satisfy: for any $x,y \in X_i$, 
\begin{equation}
	\begin{array}{ll}
		|F\circ \theta_i(x) F\circ \theta_i(y)|
		&=(1\pm \tau(\delta))|\theta_i(x)\theta_i(y)|\\
		&=(1\pm \tau(\delta))(|xy|\pm \tau_i)\\
	\end{array}
\end{equation}
Then 
\begin{equation}
	||F\circ \theta_i(x) F\circ \theta_i(y)|-|xy||<\tau(\delta)|xy|+\tau_i.
\end{equation}
And we have a natural lift from $M$ to $X_i$, for any $x\in M$, consider the lift of $F^{-1}(x)\in Y$ to $X_i$, we get $\hat{x}\in X_i$. And for $x,y \in M$, 
\begin{equation}
	||xy|-|\hat{x}\hat{y}||<\tau(\delta)|xy|+\tau_i.
\end{equation}

\textbf{Step 2, $(m,a)$ strainers.}

Let 
\begin{equation}
l_1<\frac{inj_M}{4}.
\end{equation}
for any $x\in X_i$, and for any orthonomal basis $e_1,...,e_m \in T_xM$, consider the points 
\begin{equation}
	a_k=\exp_x(l_1e_k),b_k=\exp_x(-l_1e_k), 1\le k\le m.
\end{equation}
Since 
\begin{equation}
|Sec_M|\le K:=C(m)\kappa(\delta)(\delta l)^{-2}.
\end{equation}
A direct calculation shows that $(a_k,b_k)_{k=1}^m$ are $(m,a)$ strainer for $B(p,s)$ with 
\begin{equation}\label{4a(s)}
a(s)=C(Kl_1^2+\frac{s}{l_1})=C(C(m)\frac{\kappa(\delta)l_1^2}{\delta^2l^2}+\frac{s}{l_1}).
\end{equation}
\textbf{$a,l_1$ will be determined later.}

Let
\begin{equation}
	r=a^2 l_1.
\end{equation}
Choose maximal $\frac{r}{2}$-separated points $\{p_l\}\subset M$, for any $p_j,1\le j \le N$, by step 2, we can choose $(m,a)$ strainer $({\alpha}^j_k,{\beta}^j_k)_{k=1}^m$  with 
\begin{equation}
	\min {|\alpha_k^jx|,|\beta_k^jx|}= l_1.
\end{equation} 
Choose points $a_k^j$ ($b_k^j$) on a geodesic connecting $p_k$ and $\alpha_k^j$ ($\beta_k^j$) with 
\begin{equation}
|a_k^j p_k|=al_1,|b_k^j p_k|=al_1.
\end{equation}
Then $(a_k^j,b_k^j)_{k=1}^m$ are $(m,a)$ strainers with length $al_1$ for $B(p_j,r)$.
Denote by 
\begin{equation}
	U_j:=B(p_j,r), \ \lambda U_j:=B(p_j, \lambda r).
\end{equation}
On each $3U_j$, let 
\begin{equation}
	\phi_j:=(|a^j_1x|,...,|a^j_mx|): 3U_j \to R^m.
\end{equation}
Lift $p_j\in M$, $(a^j_k,b^j_k)_{k=1}^m\subset M$ to $X_i$, we get $\hat{p}_j\subset  X_i$, with $(m,\delta_2)$ strainer $(\hat{a}^j_k,\hat{b}^j_k)_{k=1}^m \subset X_i$ for $B(\hat{p}_j,r)$ with 
\begin{equation}\label{4delta2}
\delta_2\le C(a+(1-K)_+a^2l_1^2+\sqrt{\tau(\delta)}).
\end{equation}
By this and $r=a^2 l_1$, \eqref{4a(s)}, choose $a,l_1$ with 
\begin{equation}
a=\tau^{\frac13}(\delta), CC(m)\frac{\kappa(\delta)l_1^2}{\delta^2 l^2}\le \frac{a}{2}.
\end{equation}
For example, we can let 
\begin{equation}\label{l1}
l_1=\delta \tau^{\frac16}(\delta) l.
\end{equation}
Then Then $(\hat{a}_k^j,\hat{b}_k^j)_{k=1}^m$ are $(m,Ca)$ strainers with length $al_1$ for $B(\hat{p}_j,r)$.

\textbf{Step 3, construction and gluing.}

Consider
\begin{equation}
	\hat{\phi}:(|\hat{a}^j_1x|,...,|\hat{a}^j_mx|): 3\hat{U}_j \to R^m,
\end{equation}
where 
\begin{equation}
	\hat{U}_j:=B(\hat{p}_j,r), \lambda \hat{U}_j:=B(\hat{p}_j,\lambda r).
\end{equation}
\textbf{Then if 
\begin{equation}\label{taui}
\tau_i \le \frac14\tau(\delta)al_1,	
\end{equation}
}
then 
\begin{equation}\label{<<r=a2l}
	\begin{array}{ll}
		||\hat{a}_k\hat{p}|-|a_kp||
		&<\tau(\delta)|a_kp|+\tau_i\\
		&=\tau(\delta)al_1+\tau_i\\
		&<< r=a^2l_1.
	\end{array}
\end{equation}
Let 
\begin{equation}
	f_1:\phi_1^{-1}\circ \hat{\phi}_1: \hat{U}_1 \to U_1.
\end{equation}
If $f_{j-1}$ has defined on $\cup_{k=1}^{j-1} \hat{U}_k$, then $f_j$ is defined by 
\begin{equation}\label{construction:f_j}
	f_j:=
	\begin{cases}
		&\phi_j^{-1}\circ \hat{\phi}_j \ on \ \hat{U}_j\\
		& \phi_j^{-1}[\chi(\frac{|\hat{p}_jx|}{r})\hat{\phi}_j+(1-\chi(\frac{|\hat{p}_jx|}{r})) \phi_j\circ f_{j-1}] \ on \ (\cup_{k=1}^{j-1} \hat{U}_k)\cap (2\hat{U}_j\backslash \hat{U}_j)\\ 
		&f_{j-1} \ on \ (\cup_{k=1}^{j-1} \hat{U}_k) \backslash 2\hat{U}_j.
	\end{cases}
\end{equation}
Where $\chi(t)=1$ if $0\le t\le 1$, $0\le \chi(t)\le 1$ on $[0,2]$ and have compact support on $[0,2]$. 
By finite steps, we get 
\begin{equation}
	f:  X_i\to M
\end{equation} 

Next, we estimate $|f_j(x)F\circ \theta_i(x)|$.
For $f_1$, since
\begin{equation}
	\phi_1\circ f_1=\hat{\phi}_1=(|\hat{a}^1_1x|,...,|\hat{a}^1_mx|).
\end{equation}
and 
\begin{equation}
	\phi_1(F(\theta_i(x)))=(|a^1_1 F\circ \theta_i(x)|,...,|a^1_m F\circ \theta_i(x)).
\end{equation}
Then 
\begin{equation}
\begin{array}{ll}
|f_1(x)F\circ \theta_i(x)|
&\le (1+\kappa(\delta))|\hat{\phi}_1(x)\phi_1(F\circ\theta_i(x))|\\
&\le 2\sqrt{m}(\tau(\delta) al_1+\tau_i).
\end{array}
\end{equation}
The last inequality is by 
\begin{equation}
\begin{array}{ll}
|\hat{a}^1_kx|-|a_k^1 F\circ \theta_i(x)|&\le \tau(\delta)|a_k^1 F\circ \theta_i(x)|+\tau_i\\
&\le 2(\tau(\delta)al_1+\tau_i).
\end{array}
\end{equation}
 By the same arguments as above, we know that for any j,
\begin{equation}
|\phi_j^{-1}\circ \hat{\phi}_j F\circ \theta_i(x)|<2\sqrt{m}(\tau(\delta)al_1+\tau_i).
\end{equation}
Suppose that 
\begin{equation}
|f_{j-1}(x)F\circ \theta_i(x)|\le C_m(\tau(\delta)al_1+\tau_i).
\end{equation}
Then by \eqref{construction:f_j}, if $x\in (\cup_{k=1}^{j-1} \hat{U}_k)\cap (2\hat{U}_j\backslash \hat{U}_j)$, then
 \begin{equation}
 \begin{array}{ll}
|f_j(x)F\theta_i(x)|
&\le (1+\kappa(\delta))|\phi_j\circ f_j(x)\  \phi_j \circ (F\circ\theta_i(x))|\\
&\le (1+\kappa(\delta)) [\chi |\hat{\phi}_j(x) \phi_j\circ (F\circ \theta_i(x))|+(1-\chi)|\phi_j\circ f_{j-1}(x) \phi_j\circ (F\circ \theta_i(x))|]\\
&\le C_{m+1}(\tau(\delta)a l_1+\tau_i)
\end{array}
 \end{equation}
 By the same arguments as chapter 3, we know that for a fixed $x$,  those $p_l,\hat{p}_l$ that contribute to the construction of $f(x)$ is bounded by $N_{cover}$. So \begin{equation}\label{fjFthetaiclose}
	|f(x)F\circ \theta_i(x)|\le C(m)(\tau(\delta)al_1+\tau_i).
\end{equation}

\textbf{Step 4, We claim that}

For any point $p\in M$, and any $(m,a)$ strainer $(a_k,b_k)_{k=1}^m$ with length $al_1$.

The map 
\begin{equation}
	\phi(x):=(|a_1x|,...,|a_mx|) :B(p,r)\to R^m
\end{equation}
and the lifting strainer $(\hat{a}_k,\hat{b}_k)_{k=1}^m$ and map 
\begin{equation}
	\hat{\phi}(x):=(|\hat{a}_1x|,...,|\hat{a}_mx|):B(\hat{p},r)\to R^m
\end{equation}
satisfy
\begin{equation}\label{construction:Lipclose}
	|\phi\circ f(y)-\phi\circ f(x)-(\hat{\phi}(y)-\hat{\phi}(x))|<\kappa(\delta)|xy|.
\end{equation}

For $j=1$, we know that $f_1=\phi_1^{-1}\circ \hat{\phi}_1$. Then \eqref{construction:Lipclose} holds for $\phi_1,f_1$. In step 5 below, we will prove \eqref{construction:Lipclose} holds for $f_1$.  Suppose that for $f_1,...,f_{j-1}$, \eqref{construction:Lipclose} holds. We will prove that \eqref{construction:Lipclose} holds for $f_j$.

For any $x,y \in B(\hat{p}_j, 3r)$, suppose that $x,y \in 2\hat{U}_j\backslash \hat{U}_j$ (the other case can be checked almost the same), recall that
\begin{equation}
	\chi_j(x)=\chi(\frac{|\hat{p}_jx|}{r}),
\end{equation}
Then by \eqref{construction:f_j}, we have
\begin{equation}\label{phijfjy-x}
	\begin{array}{ll}
		&\phi_j\circ f_j(y)-\phi_j\circ f_j(x)-(\hat{\phi}_j(y)-\hat{\phi}_j(x))\\
		&=(1-\chi_j(y)) [\phi_j \cdot f_{j-1}(y)-\hat{\phi}_j(y)]-(1-\chi_j(x)) [\phi_j \cdot f_{j-1}(x)-\hat{\phi}_j(x)]\\
		&=(1-\chi_j(y))(\phi_j \cdot f_{j-1}(y)-\phi_j \cdot f_{j-1}(x)-(\hat{\phi}_j(y)-\hat{\phi}_j(x)))+[\chi_j(x)-\chi_j(y)](\phi_j\circ f_{j-1}(x)-\hat{\phi}_j(x))
	\end{array}
\end{equation}
By induction hypothesis, 
\begin{equation}\label{phijfj-1y-x}
	\phi_j \cdot f_{j-1}(y)-\phi_j \cdot f_{j-1}(x)-(\hat{\phi}_j(y)-\hat{\phi}_j(x))\le \kappa(\delta)|xy|.
\end{equation}
Note that 
\begin{equation}\label{chijx-y}
	\chi_j(x)-\chi_j(y)\le \frac{L}{r}|xy|
\end{equation}
and
\begin{equation}\label{phijfj-1-hatphij}
	|\phi_j\circ f_{j-1}(x)-\hat{\phi}_j(x)|<(\tau(\delta)al_1+\tau_i)
\end{equation}
Since
\begin{equation}
	a=\tau^{\frac13}(\delta),r=a^2 l_1.
\end{equation}

By the above two inequalities,
\begin{equation}\label{tau13delta}
	\frac{\tau(\delta)al_1}{r}=\frac{\tau(\delta)}{a}=\tau^{\frac23}(\delta)
\end{equation}
Then by \eqref{phijfjy-x}, \eqref{phijfj-1y-x}, \eqref{chijx-y} and \eqref{tau13delta},
\begin{equation}
	|\phi_j\circ f_j(y)-\phi_j\circ f_j(x)-(\hat{\phi}_j(y)-\hat{\phi}_j(x))|<\kappa(\delta)|xy|.
\end{equation}
Hence we have proved \eqref{construction:Lipclose} for $\phi_j, f_j$.

\textbf{Step 5, prove \eqref{construction:Lipclose} for $f_j,\phi$.}
\begin{equation}
	\begin{array}{ll}
		\phi(y)-\phi(x)
		&=(|\hat{a}_1y|-|\hat{a}_1x|,...,|\hat{a}_my|-|\hat{a}_mx|)\\
		&=(-\cos \hat{a}_1xy|xy|+o(|xy|),...-\cos \hat{a}_mxy |xy|+o(|xy|))
	\end{array}
\end{equation}
\begin{equation}
	\begin{array}{ll}
		&\phi \circ f_j(y)-\phi\circ f_j(x)\\
		&=(|a_1 f(y)|-|a_1f(x)|,...,|a_m f(y)|-|a_mf(x)|)\\
		&=(-\cos \tilde{\angle} a_1f(x)f(y)|f(x)f(y)|+o(|f(x)f(y)|),...,-\cos \tilde{\angle} a_mf(x)f(y)|f(x)f(y)|+o(|f(x)f(y)|))
	\end{array}
\end{equation}

By the above two inequalities, \eqref{construction:Lipclose} is  equivalent to prove that
\begin{equation}\label{equivalent}
	|\cos \angle a_k f_j(x)f_j(y)\frac{|f_j(x)f_j(y)|}{|xy|}-\cos \angle \hat{a}_k xy|<\kappa(\delta).
\end{equation}
Note that since \eqref{construction:Lipclose} holds for $\phi_j,f_j$, then for $1\le k \le m$, 
\begin{equation}\label{holdsforphijfj}
	|\cos \angle a^j_k f_j(x)f_j(y)\frac{|f_j(x)f_j(y)|}{|xy|}-\cos \angle \hat{a}^j_k xy|<\kappa(\delta).
\end{equation}

Since $(a_k,b_k)_{k=1}^m$ and $(a_k^j,b_k^j)_{k=1}^m$ are $(m,a)$ strainers, by e.g.\cite{Burago1992ad}, we have  
\begin{equation}\label{akfjchaijie}
	|\cos \angle a_k f_j(x)f_j(y)-\sum_{l=1}^m \cos \angle a_kf_j(x)a_l^j \cos \angle a_l^j f_j(x)f_j(y)|<\kappa(a).
\end{equation}
Since $(\hat{a}_k,\hat{b}_k)_{k=1}^m$ and $(\hat{a}_k^j,\hat{b}_k^j)_{k=1}^m$ are $(m,Ca)$ strainers, by e.g.\cite{Burago1992ad} (with a small modification), we have 
\begin{equation}\label{hatakxchaijie}
	|\cos \angle \hat{a}_k xy-\sum_{l=1}^m\cos \hat{a}_k x \hat{a}^j_l \cos \hat{a}^j_l xy|<\kappa(\tau(\delta)).
\end{equation}
By \eqref{fjFthetaiclose}, we know that 
\begin{equation}
||a_k f_j(x)|-|\hat{a}_k x||<C_m(\tau(\delta)al+\tau_i),
\end{equation}
then since the following two real angles and comparison angles for $(m,a=\tau^{\frac13}(\delta))$ strainers by at most $1000 a$, then
\begin{equation}\label{angleclose}
	|\angle a_k f_j(x)a_l^j-\angle \hat{a}_k x \hat{a}_l^j|<\kappa(\delta).
\end{equation}
Then by \eqref{hatakxchaijie},\eqref{akfjchaijie}, \eqref{holdsforphijfj} and \eqref{angleclose},
\eqref{equivalent} holds.
Hence \eqref{construction:Lipclose} holds.
\end{proof}
\begin{remark}\label{remark4}
From the proof above, by \eqref{l1} and \eqref{taui}, we know that we can let
\begin{equation}
 d_{GH}(X_i,Y)=\tau_i=\frac14 \tau(\delta) al_1=\frac14 \tau(\delta)\tau^{\frac13}(\delta)\cdot\delta \tau^{\frac16}(\delta)l=\frac14 \tau^{\frac32}(\delta)\delta l.
\end{equation}
So in Theorem 1.1, we can let
\begin{equation}
\tau_1(\delta)=\frac14\tau^{\frac32}(\delta).
\end{equation} 
\end{remark}

\section{Prove that f is a fiber bundle}
In fact, \eqref{construction:Lipclose} holds not only for $(m,a)$ strainer. It's easy to show that \eqref{construction:Lipclose} also holds for obtuse chart. For later use and readers' convenience, we show a proof below.

Recall that in the above construction of $f:X_i\to M$, we have chosen $a=\tau^{\frac13}(\delta)$ and $l_1=\delta \tau^{\frac16}(\delta)l$, see \eqref{l1}.
\begin{prop}
Let $x\in M$ and $A_1,...,A_m\in M$, For any charts 
	\begin{equation}
		\psi(x):=(|A_1x|,...,|A_mx|): B(x,R)\subset M \to R^m
	\end{equation}
	with 
	\begin{equation}
		d_x dist_{A_i}(\nabla_x dist_{A_j})<0, \ for \ i \neq j, \  a l_1 \le |A_ix|,|B_ix|\le 2a l_1, 
	\end{equation}
	and 
	\begin{equation}
		\tau(\delta)l_1<<R<\frac12 a^2l_1.
	\end{equation}
	and the lift
	\begin{equation}
		\hat{\psi}(x):=(|\hat{A}_1x|,...,|\hat{A}_mx|): B(\hat{x},R)\subset X_i \to R^m.
	\end{equation}
	We have,
	\begin{equation}\label{obtuseLipclose}
		|\psi\circ f(y)-\psi\circ f(x)-(\hat{\psi}(y)-\hat{\psi}(x))|<\kappa(\delta)|xy|.
	\end{equation}
\end{prop}
\begin{proof}
	Consider $A_1$, then there exists $a_2,...,a_m, B_1, b_2...,b_m\in M$ with 
	\begin{equation}
		a l_1 \le |A_1x|,|B_1x|,|a_kx|,|b_kx|\le 2a l_1, 2\le k \le m.
	\end{equation}
	such that $(A_1,B_1),(a_k,b_k),2\le k\le m$ form an $(m,a)$ strainer at p. Then by \eqref{construction:Lipclose}, the map 
	\begin{equation}
		\varphi(x):=(|A_1x|,|a_2x|,...,|a_mx|):B(x,R)\subset M \to R^m
	\end{equation}
	and the lift 
	\begin{equation}
		\hat{\varphi}(x):(|\hat{A}_1x|,|\hat{a}_2x|,...,|\hat{a}_mx|): B(\hat{x},R)\subset X \to R^m.
	\end{equation}
	satisfy
	\begin{equation}
		|\varphi\circ f(y)-\varphi\circ f(x)-(\hat{\varphi}(y)-\hat{\varphi}(x))|<\kappa(\delta)|xy|.
	\end{equation}
	In particular,
	\begin{equation}
		|(|A_1 f(y)|-|A_1f(x)|)-(|\hat{A}_1y|-|\hat{A}_1x|)|\le \kappa(\delta)|xy|.
	\end{equation}
	By the same argument, we can prove that for any $1\le k \le m$, 
	\begin{equation}
		|(|A_k f(y)|-|A_kf(x)|)-(|\hat{A}_ky|-|\hat{A}_kx|)|\le \kappa(\delta)|xy|.
	\end{equation}
	Then we get \eqref{obtuseLipclose}.
\end{proof}

\begin{thm}\label{G(dist)}
Let $R$ be as above. For any charts in the above proposition,
	\begin{equation}
		\psi(x):=(|A_1x|,...,|A_mx|): B(x,R)\subset M \to R^m
	\end{equation}
	with 
	\begin{equation}
		d_x dist_{A_i}(\nabla_x dist_{A_j})<-C_{obtuse}<0, \ for \ i \neq j, \  a l_1 \le |A_ix|,|B_ix|\le 2a l_1,
	\end{equation}
	There exist positive integer $N_1,N_2$ and positive real number $C_d$ 
where $N_1,N_2$ depend on dimension m. $C_d$ only depend on $C_{obtuse}$. For any 
\begin{equation}
	r_x<<r=a^2l_1
\end{equation} 
$f:X_i \to M$ constructed in section 2 satisfy:
	\begin{equation}
		\psi\circ f=G(dist_{\hat{a}_1},...,dist_{\hat{a}_N},dist_{\hat{p}_{k_1}},...,dist_{\hat{p}_{k_{N_2}}}): B(x,r_x) \to R^m,
	\end{equation}
	where $\hat{p}_{k_1},...,\hat{p}_{k_{N_2}}\in X_i$ are some points of $\{\hat{p}_k\}_{k=1}^N$ in section 4. $\hat{a}_1,...,\hat{a}_{N_1}\in X_i$ are some strainer points in section 4. $G$ is smooth on an open neighborhood of the distance tuples, and the first partial derivatives of $G$ are bounded by a constant $C_d$. 
\end{thm}
\begin{proof}
	We prove by dimension induction for $f_j$. By the construction \eqref{construction:f_j}, we know that
	\begin{equation}
	\begin{array}{ll}
\phi\circ f_1
&=\psi\circ \phi_1^{-1}\circ\hat{\phi}_1\\
&=\psi\circ \phi_1^{-1}(dist_{\hat{a}_1},...,dist_{\hat{a}_m})
\end{array}
\end{equation}
	Then 
	\begin{equation}
		\psi\circ \phi_1^{-1}:R^m \to R^m
	\end{equation}
	is a smooth bi-Lipschitz homeomorphism and the first partial derivative are bounded by some number $C_1$. Where $C_1$ depends on $C_{obtuse}$.
Suppose that this theorem holds for $f_1,...,f_{j-1}$, we will prove that it holds for $f_j$. Suppose that $x\in \cup_{k=1}^j \hat{U}_k$. If $x\notin 2\hat{U}_j$, then $f_j=f_{j-1}$. If $x\in \hat{U}_j$, then by \eqref{construction:f_j},
\begin{equation}
f_j=\phi_j^{-1}\circ \hat{\phi}_j.
\end{equation}
\begin{equation}
\psi\circ f_j=\psi\circ \phi^{-1}_j(dist_{\hat{a}^j_1},...,dist_{\hat{a}^j_m}).
\end{equation}
$\psi\circ \phi_j^{-1}$ is smooth and, the first partial derivative is bounded by $C_1$. 
By \eqref{construction:f_j}, if
	\begin{equation}
		x\in \cup_{k=1}^{j-1} \hat{U}_k \cap (2\hat{U}_j \backslash \hat{U}_j).
	\end{equation}
	then
	\begin{equation}
		f_j=\phi_j^{-1}[\chi_j \hat{\phi}_j+(1-\chi_j)\phi_j\circ f_{j-1}].
	\end{equation}
	Then 
	\begin{equation}\label{psifj=}
		\psi\circ f_j=\psi\circ \phi_j^{-1}[\chi_j \hat{\phi}_j+(1-\chi_j)\phi_j\circ f_{j-1}].
	\end{equation}
	$\psi\circ \phi_j^{-1}$ is a smooth and the first derivative is bounded by $C_1$. 

\begin{equation}\label{semi1}
\chi_j\hat{\phi}_j+(1-\chi_j)\phi_j\circ f_{j-1}=\phi_j\circ f_{j-1}+\chi_j(\hat{\phi}_j-\phi_j\circ f_{j-1}).
\end{equation}	
By \eqref{phijfj-1-hatphij}, 
\begin{equation}
|\hat{\phi}_j-\phi_j\circ f_{j-1}|<C(\tau(\delta)l_1+\tau_i),
\end{equation}
and note that 
\begin{equation}
	\chi_j'\le \frac{1}{r}, a=\tau^{\frac13}(\delta).
\end{equation}
we have
\begin{equation}\label{semi2}
\begin{array}{ll}
|(\hat{\phi}_j-\phi_j\circ f_{j-1})\chi_j'|
&\le \frac{C(\tau(\delta)l_1+\tau_i)}{r}\\
&\le \frac{2C\tau(\delta)l_1}{a^2l}\\
&=\frac{2C\tau(\delta)l_1}{\tau^{\frac23}(\delta)
l_1}\\
&=2C \tau^{\frac13}(\delta).
\end{array}
\end{equation}
By induction hypothesis, there is an integer $l_1,l_2$,
	\begin{equation}\label{semi3}
		\phi_j\circ f_{j-1}=G_{j-1}(dist_{\hat{a}_1},...,dist_{\hat{a}_{N_{l_1}}},dist_{\hat{p}_{k_1}},...,dist_{\hat{p}_{k_{l_2}}})
	\end{equation}
	And the first partial derivative of $G_{j-1}$ are bounded by a constant $C_{j-1}$.
	Then by \eqref{psifj=}, \eqref{semi1},\eqref{semi2} and \eqref{semi3}, $\psi\circ f_j$ can be written as 
	\begin{equation}
		\psi\circ f_j=G_j(dist_{\hat{a}_1},...,dist_{\hat{a}_{N_{l_1}}},dist_{\hat{p}_{k_1}},...,dist_{\hat{p}_{k_{l_2}}},dist_{\hat{a}^j_1},...,dist_{\hat{a}^j_m}, dist_{\hat{p}_j}).
	\end{equation}
	with the distance functions of the chart $\hat{\phi}_j$ and $\hat{p}_j$ added. And there exits $C_j$, such that the partial derivative of $G_j$ are bounded by $C_j$. 
Note that for $y\in B(x,R)\subset X_i$, by \eqref{construction:f_j}, the strainers 
\begin{equation}
(dist_{\hat{a}_1^l},...,dist_{\hat{a}_m^l}):B(\hat{p_l},3r)\subset X_i \to R^m
\end{equation}
may contribute to $f(y)$ if 
\begin{equation}
|y \hat{p}_l|\le 2r.
\end{equation}
\end{proof}
The number 
\begin{equation}
\# \{\hat{p}_l: |\hat{p}_l y|\le 2r \ for\ some \ y\in B(x,r_x)\}
\end{equation}
is bounded by a constant, this constant only depend on m. Note that $\chi(\frac{|\hat{p}_lx|}{r})$ contribute to $f(x)$ only if 
\begin{equation}
r\le |\hat{p}_lx|\le 2r.
\end{equation}
So for those $\hat{p}_l$, $\chi(\frac{|\hat{p}_lx|}{r})$ is a smooth function for $B(x,r_x)$ since $r_x<<r$.

\begin{thm}\label{thmfiberbundletoM}
$f:X_i\to M$ is a fiber bundle.
\end{thm}
\begin{proof}
\textbf{Step 1, construct obtuse chart.}	

Let us first consider $R^m$, for the orthonormal basis, 
	\begin{equation}
		e_1=(1,...,0),e_2=(0,1,...,0),e_m=(0,...,1)
	\end{equation}
	we can choose the unit vector 
	\begin{equation}
		v=(-\frac{1}{\sqrt{m}},...,-\frac{1}{\sqrt{m}}).
	\end{equation}
	Then 
\begin{equation}
\begin{array}{ll}
&e_i\cdot v=-\frac{1}{\sqrt{m}},\\ 
&\angle(e_i,v)>\frac{\pi}{2}+\frac{1}{2\sqrt{m}}.
\end{array}
\end{equation}
	Now, move $e_i$ slightly to the direction v to make that $e_i,e_j,v$ form obtuse angles. In fact, let
	\begin{equation}
		v_i=\frac{1}{|e_i+tv|}(e_i+tv), 
	\end{equation}
	then we want that 
	\begin{equation}
		(e_i+tv)\cdot v<0, \ (e_i+tv)(e_j+tv)<0.
	\end{equation}
	Since 
	\begin{equation}
		(e_i+tv)v=t-\frac{1}{\sqrt{m}}, \ (e_i+tv)(e_j+tv)=t^2-\frac{2t}{\sqrt{m}},
	\end{equation}
	we can choose that $t=\frac{1}{2\sqrt{m}}$, then
	\begin{equation}
		(e_i+tv)v=-\frac{1}{2\sqrt{m}}, \ (e_i+tv)(e_j+tv)=-\frac{3}{4m}.
	\end{equation}
	Since every point of M is an $(m,a)$ strained point, then for any $x\in M$, there exists a $1\pm \kappa(\delta)$ bi-Lipschitz homeomorphism from $S^{n-1}(1)$ to $\Sigma_x$. This bi-Lipschitz take $v,v_1,...,v_m$ to $\xi_0,\xi_1,...,\xi_m\in \Sigma_x$, along these directions, we can get points 
	\begin{equation}
	A_i=\exp_x(\frac32al_1\xi_i),i=0,1,...,m
	\end{equation}
and obtuse distance coordinate
	\begin{equation}
		\psi(x):=(|A_1x|,...,|A_mx|): B(x,a^2 l_1)\subset M \to R^m
	\end{equation}
	with 
	\begin{equation}\label{step1obtusechart}
		d_x dist_{A_i}(\nabla_x dist_{A_j})<-\frac{1}{10m}, \ for \ i \neq j, \  a l \le |A_ix|,|B_ix|\le 2a l,
	\end{equation}
	and $A_0\subset M$, such that 
\begin{equation}\label{a0pai>pi2}
		\tilde{\angle} A_0 x A_i >\frac{\pi}{2}+\frac{1}{10\sqrt{m}}
	\end{equation}
	Then $(|A_0x|,...,|A_mx|)$ is a tight map. 

\textbf{Step 2, add distance functions to components of $\psi\circ f$ to get semiconcave functions}.

To check $f:X_i\to M$ is a fiber bundle. For any $x\in X_i$, let $\hat{A}_0,\hat{A}_1,...,\hat{A}_m\in X_i$ be the lifts of $A_0,A_1,...,A_m \in M$ in step 1. Then by \eqref{step1obtusechart} and \eqref{a0pai>pi2},
 \begin{equation}
	\hat{\psi}(x):=(|\hat{A}_1x|,...,|\hat{A}_mx|): B(x,r_x)\to R^m
\end{equation}
is a tight map with 
\begin{equation}\label{hatAi}
d_x dist_{\hat{A}_i}(\nabla_x dist_{\hat{A}_j})<-\frac{1}{10m}, \ for \ i \neq j, \ d_x dist_{\hat{A}_i}(\nabla_x dist_{\hat{A}_0})<-\frac{1}{20\sqrt{m}}.
\end{equation}

By theorem \ref{G(dist)}, there exists $N_1,N_2,C_d$, we can write 
	\begin{equation}
		\psi\circ f(x)=G(|\hat{a}_1x|,...,|\hat{a}_{N_1}x|,|\hat{p}_{k_1}x|,...,\hat{p}_{k_{N_2}}x|):=(g_1,...,g_m): B(x,r_x)\subset X_i \to R^m
	\end{equation}
	for points $\hat{p}_{k_1},...,\hat{p}_{k_{N_2}}\in X_i$ and strainer points $\hat{a}_1,...,\hat{a}_{N_1}\in X_i$. 
And the first partial derivative of each $g_i$ is bounded by $C_d$. Note that $g_i$ is not necessarily semiconcave. 

Note that for the strainers $dist_{\hat{a}_k^j}$, only for those $\hat{p}_j$ with 
\begin{equation}
	|\hat{p}_jy|<2r \ for \ some \ y\in B(x,r_x),
\end{equation}
these $dist_{\hat{a}_k^j}$ contribute to $f$. Since these $\hat{p}_j$ are $\frac{r}{3}=\frac{a^2l_1}{3}$ separated. The number of these $\hat{p}_j$ is bounded by a constant C, hence the number $N_1$ of those $\hat{a}_k$ is bounded by $Cm$. 
Note that since for and $1\le k \le N_1$, the strainer points $a_k,b_k$ satisfy
\begin{equation}
	\tilde{\angle} \hat{a}_k x \hat{b}_k \ge \pi-a.
\end{equation}
Then $dist_{\hat{a}_k}+dist_{\hat{b}_k}$ is $2a$ Lipschitz on $B(p,a^2 l)$. For $1\le k \le N_2$,
those $\hat{p}_k$ with 
\begin{equation}
r\le |\hat{p}_ky|\le 2r \ for \ some \ y \in B(x,r_x).
\end{equation}
Since only for those k, the first derivative of $\chi(\frac{|\hat{p}_ky|}{r})$ is not zero for some $y\in B(x,r_x)$. For those k,
we choose points $\hat{q}_k$, with 
\begin{equation}
|\hat{q}_kx|\ge r=a^2l
\end{equation}
and
\begin{equation}
\tilde{\angle} \hat{p}_k x \hat{q}_k>\pi-a.
\end{equation}
Then $dist_{\hat{p}_k}+dist_{\hat{q}_k}$ is $2a$ Lipschitz. 
Let 
	\begin{equation}
		Q(x):=100C_d[\sum_{k=1}^{N_1} (dist_{\hat{a}_k}+dist_{\hat{b}_k})+\sum_{k=1}^{N_2} (dist_{\hat{p}_k}+dist_{\hat{q}_k})]
\end{equation}

Then $Q$ is $200amCC_d$ Lipschitz on $B(p,a^2 l)$,
\begin{equation}\label{LipQ}
Lip Q <200amCC_d.
\end{equation}
Then the first partial derivative of 
	\begin{equation}\label{hi=gi+Q+ta0}
\begin{array}{ll}
		&h_i(dist_{\hat{a}_{k_1}},...,dist_{\hat{a}_{k_{N_1}}},dist_{\hat{b}_{k_1}},...,dist_{\hat{b}_{k_{N_1}}},dist_{\hat{p}_{l_1}},...,dist_{\hat{p}_{l_{N_2}}},dist_{\hat{q}_{l_1}},...,dist_{\hat{q}_{l_{N_2}}}, dist_{\hat{A}_0})\\
&:=g_i+Q+tdist_{\hat{A}_0}, 1\le i \le m.
\end{array}
	\end{equation}
	is positive for any $t>0$. Then $h_i$ are semiconcave functions. 
	
\textbf{Step 3, prove that $\psi\circ f$ is a fiber bundle}

By \eqref{obtuseLipclose}, we have 
	\begin{equation}\label{Step3phiy-phix}
		|\psi\circ f(y)-\psi\circ f(x)-(\hat{\psi}(y)-\hat{\psi}(x))|<\kappa(\delta)|xy|.
	\end{equation}
 Since $g_i$ and $dist_{\hat{A}_i}$ are $\kappa(\delta)$-Lipschitz close, then $g_i$ are $1\pm \kappa(\delta)$ Lipschitz. By \eqref{hatAi},
	\begin{equation}\label{distainabladistaj}
		d_x dist_{\hat{A}_i}(\nabla_x dist_{\hat{A}_j})<-\frac{1}{10m}, \ for \ i \neq j, \ d_x dist_{\hat{A}_i}(\nabla_x dist_{\hat{A}_0})<-\frac{1}{20\sqrt{m}}.
	\end{equation}
	
By this, \eqref{hi=gi+Q+ta0}, \eqref{LipQ} and \eqref{Step3phiy-phix}
	\begin{equation}
Lip(h_i-dist_{\hat{A}_i})\le \kappa(\delta)+t+200am CC_G. 
\end{equation}
Choose $\delta$ sufficiently small, then $a=\tau^{\frac13}(\delta)$ and $\kappa(\delta)$ in \eqref{Step3phiy-phix} very small, choose t, to let
\begin{equation}\label{LipQ<<t}
\kappa(\delta)<t<\frac{1}{100m^{100}}, Lip Q\le 200amCC_G<t^2.
\end{equation}
Then by the above two inequalities, we have 
\begin{equation}\label{Liphi-dist}
Lip(h_i-dist_{\hat{A}_i})<\frac{1}{20m^{100}}
\end{equation}
For $i,j\neq 0, i\neq j$, since $h_i,h_j$ are 2-Lipschitz.
By \eqref{distainabladistaj}, \eqref{Liphi-dist} and proposition\eqref{proplipclose}, we have 
\begin{equation}
		\begin{array}{ll}
			dh_i(\nabla h_j)
&\le d_x dist_{\hat{A}_i}(\nabla dist_{\hat{A}_j})+\frac{1}{m^{20}}\\
&\le -\frac{1}{10m}+\frac{1}{m^{20}}\\
&\le -\frac{1}{20m}.
\end{array}
\end{equation}

Let 
	\begin{equation}
h_0=tdist_{\hat{A}_0}+Q, \ \tilde{h}_0=\frac{h_0}{t}=dist_{\hat{A}_0}+\frac{Q}{t}.
	\end{equation}
Then by \eqref{LipQ<<t},
\begin{equation}
Lip(\tilde{h_0}-dist_{\hat{A}_0})<t,\ Lip(h_i-dist_{\hat{A}_i})<10t.
\end{equation}
Then by Proposition \ref{proplipclose}, \eqref{LipQ}, \eqref{Liphi-dist}, \eqref{a0pai>pi2} and \eqref{LipQ<<t}, for $i\neq 0$, we have 
\begin{equation}
\begin{array}{ll}
d_x(\tilde{h}_0)(\nabla h_i)&\le d_x(dist_{\hat{A}_0})(\nabla dist_{\hat{A}_i)})+100\sqrt{t}\\
&\le -\frac{1}{20\sqrt{m}}+100\sqrt{t}\\
&<-\frac{1}{\sqrt{m}}.
\end{array}
\end{equation}
\begin{equation}
\begin{array}{ll}
d_xh_i(\tilde{h}_0)&\le d_x(dist_{\hat{A}_i})(\nabla dist_{\hat{A}_0})+100\sqrt{t}\\
&\le-\frac{1}{20\sqrt{m}}+100\sqrt{t}\\
&<-\frac{1}{\sqrt{m}}.
\end{array}
\end{equation}

\begin{equation}
\begin{array}{ll}
d_x(h_0)(\nabla h_i)<-\frac{t}{\sqrt{m}}.
\end{array}
\end{equation}
and 
\begin{equation}
d_xh_i(\nabla h_0)<-\frac{t}{\sqrt{m}}.
\end{equation}
Then 
\begin{equation}
		(h_0, h_1,...,h_m): B(x,r_x) \to R^{m+1}
	\end{equation}
	is a tight map. Note that
\begin{equation}
 \psi\circ f=(g_1,...,g_m)=(h_1-h_0,...,h_m-h_0):B(x,r_x)\to R^m
\end{equation}
 is proper.  By theorem \ref{lemmafi-f0}, 
	\begin{equation}
		(h_1-h_0,...,h_m-h_0):B(x,r_x)\to R^m
	\end{equation}
	is a fiber bundle. Then $\psi \circ f$ is a fiber bundle. 
	Then $f$ is a fiber bundle.
\end{proof}

\section{From fiber bundle map $f:X_i \to M$, to get a fiber bundle map $X_i\to Y$.}
Recall that we have a $1\pm \tau(\delta)$ bi-Lip homeomorphism
\begin{equation}
F:(Y,d)\to (M,g).
\end{equation}
Consider the fiber bundle map in theorem \ref*{thmfiberbundletoM},
\begin{equation}
f_i:X_i\to M.
\end{equation}
Then 
\begin{equation}
F^{-1}\circ f:X_i \to Y
\end{equation}
is a fiber bundle map.
Let $\theta_i:X_i \to Y$ be the  $\tau_i$ Gromov-Hausdorff approximation. Note that the preceding estimates do not imply that for $x\in X_i$, 
\begin{equation}
|F^{-1}\circ f(x)\theta_i(x)| \to 0 \ as \ i\to \infty.
\end{equation}
\textbf{Although in section 3, we have constructed a $1\pm \kappa(\delta)$ bi-Lipschitz $F:(Y,d)\to (M,g)$. In order to get a $\kappa(\delta)$-almost Lipschitz submersion. We will construct another similar $\kappa(\delta)$-bi-Lipschitz homeomorphism $H:(Y,d)\to (M,g)$ corresponding to $f:X_i\to Y$.}

The construction is similar to Fujioka's construction, but in this case it's non-collapsed. 
See also the construction in \cite{Burago1992ad} and \cite{WSSnewproof}.
\begin{thm}
There exists a locally $1\pm \kappa(\delta)$ bi-Lipschitz homeomorphism $H:(Y,d)\to (M,g)$, i.e. for $z_1,z_2\in \cup_{k=1}^N \bar{U}_k$ with $|z_1z_2|<a^2l$, we have 
\begin{equation}
||H(z_1)H(z_2)|-|z_1z_2||<\kappa(\delta)|z_1z_2|.
\end{equation}
And for the fiber bundle map constructed in the last section, $f:X_i \to Y$ and the $\tau_i$ Gromov-Hausdorff approximation $\theta_i:X_i \to Y$, we have
\begin{equation}
|H\circ \theta_i(x) \ f(x)|<C\tau_i.
\end{equation}
\end{thm}
\textbf{Step 1, construct $H:Y\to M$}

H is constructed by induction. For the maximal $\frac{r}{2}$ separated points $\{p_l\}_{l=1}^N\subset M$. Let 
\begin{equation}
\bar{p}_l=F^{-1}(p_l)\in (Y,d).
\end{equation}
 For the $(m,a)$ strainer $(a_k^l,b_k^l)_{k=1}^m$ for $p_l$. Let 
\begin{equation}\label{barakl=F-1}
\bar{a}_k^l=F^{-1}(a_k^l), \bar{b}_k^l=F^{-1}(b_k^l)\in (Y,d).
\end{equation}
Recall that $\hat{p}_l, \hat{a}_k^l, \hat{b}_k^l\in X_i$ is the lifting of $\bar{p}_l, \bar{a}_k^l, \bar{b}_k^l\in Y$ by the Gromov-Hausdroff approximation $\theta_i:X_i\to Y$.
Denote by 
\begin{equation}
\bar{U}_l:=B(\bar{p}_l,r), \lambda\bar{U}_l:=B(\bar{p}_l,\lambda r).
\end{equation}
Then 
\begin{equation}
\bar{\phi}_l:=(dist_{\bar{a}_1^l},...,dist_{\bar{a}_m^l}): 3\bar{U}_l \subset Y \to R^m
\end{equation}
is a bi-Lipschitz. Recall that 
\begin{equation}
\phi_l=(dist_{a_1^l},...,dist_{a_m^l}): 3U_l \subset M \to R^m.
\end{equation}
Define 
\begin{equation}\label{H1def}
H_1:=\phi_1^{-1}\circ \bar{\phi}_1: \bar{U}_1\to M.
\end{equation}
If $H_{j-1}$ has been defined on $\cup_{k=1}^{j-1}\bar{U}_k$, then $H_j$ can be defined on $\cup_{k=1}^{j}\bar{U}_k$ as follows:
\begin{equation}\label{defHj}
H_j:=\begin{cases}
&\phi_j^{-1}\circ \bar{\phi}_j, \ if \ x\in \bar{U}_j\\
&H_{j-1}, \ if \ x\in \cup_{k=1}^{j-1}\bar{U}_k\backslash 2\bar{U}_j.\\
&\phi_j^{-1}(\bar{\chi}_j\bar{\phi}_j(x)+(1-\bar{\chi}_j)\phi_j \circ H_{j-1})) \ if \ x\in \cup_{k=1}^{j-1}\bar{U}_k\cap (2\bar{U}_j\backslash \bar{U}_j).
\end{cases}
\end{equation}
Where 
\begin{equation}
\chi_j(x)=\chi_j(\frac{|\bar{p}_jx|}{r}),
\end{equation}
$\chi_j(t)$ is a smooth function on $[0,2)$, $\chi_j(t)=1$ for $t\in [0,1]$, $0\le \chi_j(t)\le 1$ and $\chi_j(t)$ has compact support in $[0,2)$, $|\chi_j'(t)|\le L$. 
Eventually, we can define 
\begin{equation}
H:   Y \to M.
\end{equation}
\textbf{Step 2, estimate $|H(x)F(x)|$}

For any $x\in  Y$, note that only those $\bar{p}_k$ with $|\bar{p}_kx|\le 2r$ contribute to the construction of $H(x)$. Since Y has curvature $\ge -1$, these $\bar{p}_k$ are $\frac{r}{3}=\frac{a^2l_1}{3}$-separated, and the volume of $B(\bar{p}_k,r)$ is $1\pm \kappa(\delta)$ bi-Lip close to the volume of r ball in the Hyperbolic space. \textbf{Then the number of these $\bar{p}_k$ is bounded by a constant $N_{cover}$. But for the arguments below, we just write $1,...,j-1,j,...,N_{cover}$ for simplicity.}

\begin{equation}\label{H1(x)F(x)}
\begin{array}{ll}
|H_1(x)F(x)|&=|\phi_1^{-1}\circ \bar{\phi}_1(x) F(x)|\\
&\le 2|\bar{\phi}_1(x)-\phi_1\circ F(x)|\\
&\le 4\sqrt{m}\tau(\delta)l_1.
\end{array}
\end{equation}
The last inequality is by \eqref{barakl=F-1} and F is a $1\pm \tau(\delta)$ bi-Lipschitz, i.e.
\begin{equation}
\begin{array}{ll}
||\bar{a}^1_kx|-|\hat{a}_k^1F(x)||
&=||\bar{a}^1_kx|-|F(\bar{a}_k^x)F(x)||\\

&\le \tau(\delta)l_1.
\end{array}
\end{equation}
Now suppose that 
\begin{equation}\label{SupposeHj-1F(x)<}
|H_{j-1}(x)F(x)|\le 2^{j}\sqrt{m}\tau(\delta)l_1.
\end{equation}
For $x\in \cup_{k=1}^j \bar{U}_k$. If $x\in \bar{U}_j$, then $H_j=\phi_j\circ \bar{\phi}_j^{-1}$. By the same argument as \eqref{H1(x)F(x)}, we can prove that 
\begin{equation}\label{phiphi-F(x)}
|\phi_j\circ \bar{\phi}_j^{-1}(x)F(x)|\le 2^j\sqrt{m}\tau(\delta)l_1.
\end{equation}
If $x\in \cup_{k=1}^{j-1}\bar{U}_j \cap (2\bar{U}_j\backslash \bar{U}_j)$, then 
\begin{equation}\label{Hj(x)F(x)}
\begin{array}{ll}
|H_j(x)F(x)|
&=|\phi_j^{-1}(\bar{\chi}_j\bar{\phi}_j(x)+(1-\bar{\chi}_j)\phi_j \circ H_{j-1})(x) F(x)|\\
&\le 2|\bar{\chi}_j\bar{\phi}_j(x)+(1-\bar{\chi}_j)\phi_j \circ H_{j-1}(x)-\phi_j\circ F(x)|\\
&\le2\bar{\chi}_j(x) |\bar{\phi}_j(x)-\phi_j\circ F(x)|
+2(1-\bar{\chi}_j(x))|\phi_j\circ H_{j-1}(x)-\phi_j\circ F(x)|\\
&\le 2^{j+1}\sqrt{m}\tau(\delta)l_1.
\end{array}
\end{equation}
The last inequality is by \eqref{SupposeHj-1F(x)<} and \eqref{phiphi-F(x)}.
Then finally we can prove that 
\begin{equation}
|H(x)F(x)|\le 2^{N_{cover}+1}\sqrt{m} \tau(\delta)l_1.
\end{equation}

\textbf{Step 3, For any $x\in  X_i$, let us estimate
\begin{equation}
|f(x)H\circ \theta_i(x)|.
\end{equation}
}

For 
\begin{equation}
x\in \hat{U}_1 \ and \ \theta_i(x)\in \bar{U}_1,
\end{equation}
by \eqref{H1def},
\begin{equation}\label{f1H1theta}
\begin{array}{ll}
|f_1(x)H_1\circ \theta_i(x)|
&=|\phi_1^{-1}\circ \hat{\phi}_1(x) \phi^{-1}_1\circ \bar{\phi}_1\circ \theta_i(x)|\\
&\le 2|\hat{\phi}_1(x)\bar{\phi}_1\circ \theta_i(x)|\\
&<2\sqrt{m}\tau_i.
\end{array}
\end{equation}
The last inequality is by
\begin{equation}
||\hat{a}_k^1(x)|-|\bar{a}_k^1 \theta_i(x)|< \tau_i \ for \ 1\le k \le m.
\end{equation}
Now suppose that there exits a constant $C_{j-1}$, for $H_{j-1}$, for 
\begin{equation}
x\in \cup_{k=1}^{j-1} \hat{U}_k \ such \ that \ \theta_i(x)\in \cup_{k=1}^{j-1} \bar{U}_k.
\end{equation}
\begin{equation}\label{fj-1Hj-1}
|f_{j-1}(x) H_{j-1}\circ \theta_i(x)|<C_{j-1} \tau_i.
\end{equation}
Then suppose that  
\begin{equation}
x\in \cup_{k=1}^{j}\hat{U}_k \ such \ that \ \theta_i(x)\in \cup_{k=1}^j \bar{U}_k.
\end{equation}
If 
\begin{equation}\label{Houxnotin2U}
x\in \cup_{k=1}^{j-1}\hat{U}_k\backslash 2\hat{U}_j, 
\end{equation}
then by \eqref{construction:f_j}, $f_j(x)=f_{j-1}(x)$, if 
\begin{equation}
\theta_i(x)\in \cup_{k=1}^{j-1}\bar{U}_k\backslash 2\bar{U}_j
\end{equation}
then $H_j\circ \theta_i(x)=H_{j-1}\circ \theta_i(x).$ Then 
\begin{equation}
\begin{array}{ll}
|f_j(x)H_j\circ
 \theta_i(x)|
&=|f_{j-1}(x)H_{j-1}\circ \theta_i(x)|\\
&<C_{j-1}\tau_i.
\end{array}
\end{equation}

It's possible that 
\begin{equation}
\theta_i(x)\in \cup_{k=1}^{j-1}\bar{U}_k\cap (2\bar{U}_j\backslash \bar{U}_j).
\end{equation}
but by \eqref{Houxnotin2U},
\begin{equation}\label{barpjx>2r}
|\bar{p}_jx|\ge 2r-2\tau_i.
\end{equation}
and by \eqref{defHj},
\begin{equation}
H_j\circ \theta_i(x)=\phi_j^{-1}[\bar{\chi}_j\cdot \bar{\phi}_j+(1-\bar{\chi}_j)\phi_j\circ H_{j-1}]\circ(\theta_i(x))
\end{equation}
Then 
\begin{equation}\label{Hjthetafj}
\begin{array}{ll}
|f_j(x)H_j\circ \theta_i(x)|
&=|f_{j-1}(x) \phi_j^{-1}[\bar{\chi}_j\cdot \bar{\phi}_j+(1-\bar{\chi}_j)\phi_j\circ H_{j-1}]|\\
&\le 2|\phi_j\circ f_{j-1}(x)-(\bar{\chi}_j\cdot \bar{\phi}_j+(1-\bar{\chi}_j)\phi_j\circ H_{j-1})\circ \theta_i(x)|\\
&\le 2[|\bar{\chi}_j(\phi_j\circ f_{j-1}(x)-\bar{\phi}_j\circ \theta_i(x))|+|\phi_j\circ f_{j-1}(x)-\phi_j\circ H_{j-1}\circ \theta_i(x)|]
\end{array}
\end{equation}
By \eqref{fj-1Hj-1},
\begin{equation}\label{<Cj-1tau}
|\phi_j\circ f_{j-1}(x)-\phi_j\circ H_{j-1}\circ \theta_i(x)||<2C_{j-1}\tau_i.
\end{equation}
Since $\bar{\chi}_j$ is $\frac{L}{r}$ Lipschitz, by \eqref{barpjx>2r}, we have 
\begin{equation}
\bar{\chi}_j(\theta_i(x))\le \frac{L\tau_i}{r}.
\end{equation}
\begin{equation}
|\bar{a}_k^j\theta_i(x)|-|a_k^jF\circ\theta_i(x)|<\tau(\delta)l_1.
\end{equation}
By \eqref{fjFthetaiclose}, we have
\begin{equation}
	|F\circ \theta_i(x)f_{j-1}(x)|<C(\tau(\delta)l_1+\tau_i)
\end{equation}
By the last three inequalities, we have
\begin{equation}\label{Zuihou<Ctau_i}
|\bar{\chi}_j(\phi_j\circ f_{j-1}(x)-\bar{\phi}_j\circ \theta_i(x))|<\frac{C\tau_i}{r}\cdot (\tau(\delta)l_1)<C\tau_i.
\end{equation}
By \eqref{Hjthetafj}, \eqref{<Cj-1tau} and \eqref{Zuihou<Ctau_i}, we have 
\begin{equation}
|f_j(x)H_j\circ \theta_i(x)|<C_j \tau_i.
\end{equation}
If $x\in \hat{U}_j$, then $f_j(x)=\phi_j^{-1}\circ \hat{\phi}_j$. If $\theta_i(x)\in  \bar{U}_j$, then $H_j\circ \theta_i(x)=\phi_j^{-1}\circ \bar{\phi}_j \circ \theta_i(x)$, then 
\begin{equation}
\begin{array}{ll}
|f_j(x)H_j\circ \theta_i(x)|
&=|f_j(x)\phi_j^{-1}\circ \bar{\phi}_j\circ \theta_i(x)|\\
&\le 2|\phi_j\circ f_j(x)\bar{\phi}_j\circ \theta_i(x)|\\
&=2|\hat{\phi}_j(x)\bar{\phi}_j\circ \theta_i(x)|\\
&<4\sqrt{m}\tau_i.
\end{array}
\end{equation}
The last inequality holds since
 \begin{equation}
	||\hat{a}_k^j(x)|-|\bar{a}_k^j \theta_i(x)||< \tau_i \ for \ 1\le k \le m.
\end{equation}
If $\theta_i(x)\notin \bar{U}_j$, then 
\begin{equation}
|\theta_i(x)\bar{p}_j|<r+2\tau_i.
\end{equation}
then 
\begin{equation}
\bar{\chi}_j(\theta_i(x))\ge 1-\frac{L\tau_i}{r}.
\end{equation}
We can also prove that 
\begin{equation}
	|f_j(x)H_j\circ \theta_i(x)|<C_j \tau_i.
\end{equation}
If $x\in \cup_{k=1}^{j-1}\cap (2\hat{U}_j\backslash \hat{U}_j)$, by similar method, we can also prove that
\begin{equation}
	|f_j(x)H_j\circ \theta_i(x)|<C_j \tau_i.
\end{equation}
Hence we have proved that if 
\begin{equation}
x\in \cup_{k=1}^N \hat{U}_k \ such \ that\ \theta_i(x) \in \cup_{k=1}^N \bar{U}_k, 
\end{equation}
then 
\begin{equation}
|f(x)H\circ\theta_i(x)|<C_{N_{cover}} \tau_i. 
\end{equation}

\textbf{Step 4,
	We claim that $H$ is a $1\pm \kappa(\delta)$ bi-Lipschitz homeomorphism onto its image in $M$.}
Recall that for the map $f:X_i \to M$, we have proved that: for any $(m,a)$ strainer $(a_k,b_k)_{k=1}^m$ for p with $|a_k p|,|b_kp|\sim al$, the map 
$(\hat{a}_k,\hat{b}_k)_{k=1}^m$ for $\hat{p}$, the map 
\begin{equation}
	\phi(x)=(|a_1 x|,...,|a_m x|):B(x,a^2l_1) \subset M \to R^m.
\end{equation}
and 
\begin{equation}
\bar{p}=F^{-1}(p), \bar{a}_k=F^{-1}(a_k), \bar{b}_k=F^{-1}(b_k) \ for \ 1\le k \le m.
\end{equation}
\begin{equation}
\bar{\phi}:=(|\bar{a}_1x|,...,|\bar{a}_mx|):B(\bar{p},a^2l_1)\subset Y \to R^m.
\end{equation}
The lift of $\bar{p},\bar{a}_k,\bar{b}_k\in Y$ to to get $\hat{p},\hat{a}_k,\hat{b}_k \in X_i$ and the map,
\begin{equation}
	\hat{\phi}(x)=(|\hat{a}_1 x|,...,|\hat{a}_m x|):B(\hat{p},a^2l_1) \subset X_i \to R^m.
\end{equation}
satisfy (\eqref{construction:Lipclose}),
\begin{equation}\label{finalfLipclose}
|\phi\circ f(y)-\phi\circ f(x)-(\hat{\phi}(y)-\hat{\phi}(x))|
<\kappa(\delta)|xy|.
\end{equation}
For any 
\begin{equation}
z_1,z_2\in \cup_{k=1}^N \bar{U}_j \subset Y.
\end{equation}
with 
\begin{equation}
|z_1z_2|<a^2l_1.
\end{equation}
Choose $x_{i,1},x_{i,2}\subset X_i$, such that 
\begin{equation}\label{xi1toz1}
|\theta_i(x_{i,1})z_1|\to 0, |\theta_i(x_{i,2})z_2|\to 0 \ as \ i\to =\infty.
\end{equation}
By \eqref{finalfLipclose},
\begin{equation}\label{phifixi1}
|\phi\circ f_i(x_{i,2})-\phi\circ f_i(x_{i,1})-(\hat{\phi}(x_{i,2})-\hat{\phi}(x_{i,1}))|<\kappa(\delta)|x_{i,1}x_{i,2}|,
\end{equation}
where $f_i:X_i \to M$ is written to show that the map $f_i$ is defined on $X_i$. By  \eqref{xi1toz1}, we have
\begin{equation}\label{fixi1Hz1to0}
\begin{array}{ll}
&\lim\limits_{i\to \infty}|f_i(x_{i,1})H(z_1)|=\lim\limits_{i\to \infty}|f_i(x_{i,1})H\circ \theta_i(x_{i,1})|<C_m \tau_i\to 0, \\ &\lim\limits_{i\to \infty}|f_i(x_{i,2})H(z_2)=\lim\limits_{i\to \infty}|f_i(x_{i,2})H\circ \theta_i(x_{i,2})|<C_m \tau_i\to 0.
\end{array}
\end{equation}
Note that 
\begin{equation}\label{barphiz1hatphi}
\lim_{i\to \infty}|\bar{\phi}(z_1)\hat{\phi}(x_{i,1})|\to 0,\ 
\lim_{i\to \infty}|\bar{\phi}(z_2)\hat{\phi}(x_{i,2})|\to 0.
\end{equation}
By \eqref{barphiz1hatphi}, \eqref{fixi1Hz1to0} and \eqref{phifixi1}, we have
\begin{equation}\label{Hz2-Hz1}
|\phi\circ H(z_2)-\phi\circ H(z_1)-(\bar{\phi}(z_2)-\bar{\phi}(z_1))|<\kappa(\delta)|z_1z_2|.
\end{equation}
Then 
\begin{equation}
H:\cup_{k=1}^N \bar{U}_j \to M
\end{equation}
is a locally $1\pm \kappa(\delta)$ bi-Lipschictz homeomorphism.

\begin{thm}\label{thm62}
$H^{-1}\circ f:X_i \to Y$ is a fiber bundle and a $\kappa(\delta)$ almost Lipschitz submersion. 
\end{thm}
\begin{proof}
Since $f:X_i \to M$ is a fiber bundle and $H^{-1}:M\to Y$ is homeomorphism, then $H^{-1}\circ f$ is a fiber bundle.

For $x,y \in X_i$ with $|xy|<a^2l$, 
let 
\begin{equation}
z_1=H^{-1}f(x),\ z_2=H^{-1} f(y).
\end{equation}
Then by \eqref{Hz2-Hz1}, we have 
\begin{equation}
|\phi\circ f(y)-\phi\circ f(x)-(\bar{\phi}H^{-1}f(y)-\bar{\phi}H^{-1}f(x))|<\kappa(\delta)|xy|.
\end{equation}
By \eqref{construction:Lipclose}, we have 
\begin{equation}
|\phi\circ f(y)-\phi\circ f(x)-(\hat{\phi}(y)-\hat{\phi}(x)|<\kappa(\delta)|xy|.
\end{equation}
Then
\begin{equation}
	| \bar{\phi}\circ H^{-1} f(y)-\bar{\phi}\circ H^{-1}f(x)-(\hat{\phi}(y)-\hat{\phi}(x))|<\kappa(\delta)|xy|.
\end{equation}
With this in hand, by chapter 6 of \cite{Fujiokafibration}, we know that $\bar{\phi}\circ H^{-1} f$ is a $a=\tau^{\frac13}(\delta)$ almost regular map in the sense of chapter 6 of \cite{Fujiokafibration}. Then by proposition 6.6 of \cite{Fujiokafibration} with a small modification, we have 
\begin{equation}\label{chapter6}
\frac{|\bar{\phi}\circ H^{-1} f(x)\bar{\phi}\circ H^{-1} f(y)|}{|xy|}-\sin(\uparrow_x^y,V_x)|<\kappa(\delta),
\end{equation}
for any $x,y \in B(p,a^2l)$ and any direction $\uparrow_x^y \in \Uparrow_x^y$, where $V_x$ denotes the space of directions of
\begin{equation}
[\bar{\phi}\circ H^{-1}\circ f]^{-1}\bar{\phi}\circ H^{-1} f(x)=(H^{-1}\circ f)^{-1}(H^{-1}\circ f(x))
\end{equation}
at x (and is nonempty). 

Since $\bar{\phi}$ is $1\pm \kappa(\delta)$ bi-Lipschitz, Then 
\begin{equation}\label{barphiH-1f}
|\bar{\phi}\circ H^{-1} f(x)\bar{\phi}\circ H^{-1} f(y)|=(1\pm \kappa(\delta))|H^{-1}f(x)H^{-1}f(y)|.
\end{equation}
By \eqref{barphiH-1f} and \eqref{chapter6}, we have 
\begin{equation}
|\frac{| H^{-1} f(x) H^{-1} f(y)|}{|xy|}-\sin(\uparrow_x^y,V_x)|<\kappa(\delta).
\end{equation}
\end{proof}

\end{document}